\documentclass[11pt,reqno]{amsart}
\usepackage[T1]{fontenc}
\usepackage{lmodern,amsmath,amssymb,mathtools}
\usepackage[margin=1.05in]{geometry}
\usepackage[hidelinks]{hyperref}
\usepackage{microtype,booktabs,placeins}
\usepackage{xcolor}
\usepackage{tikz}

\numberwithin{equation}{section}
\newtheorem{theorem}{Theorem}[section]

\newtheorem{proposition}[theorem]{Proposition}
\newtheorem{lemma}[theorem]{Lemma}
\newtheorem{corollary}[theorem]{Corollary}
\theoremstyle{definition}
\newtheorem{definition}[theorem]{Definition}
\theoremstyle{remark}
\newtheorem{remark}[theorem]{Remark}
\newtheorem{example}[theorem]{Example}
\newcommand{\C}{\mathbb C}
\newcommand{\R}{\mathbb R}
\newcommand{\dd}{\,\mathrm d}
\newcommand{\supp}{\operatorname{supp}}
\newcommand{\Lip}{\operatorname{Lip}}
\newcommand{\tr}{\operatorname{tr}}
\newcommand{\Id}{\mathrm{Id}}
\newcommand{\loc}{\mathrm{loc}}

\newcommand{\weakto}{\mathrel{\Rightarrow}}
\newcommand{\Ht}{\mathcal H}
\title[Heat flow on polynomials]{Heat flow on polynomials: A proof of the heat flow conjecture and universality}
\author{Brian C. Hall$^1$}
\address{$^1$ University of Notre Dame, Indiana, USA.}

\email{ bhall@nd.edu
}
\author{Truong Vu$^2$}

\address{$^2$ University of California Los Angeles, CA, USA.}

\email{ truongvu@math.ucla.edu
}

\date{\today}
\subjclass[2020]{Primary 30C15, 31A35; Secondary 35F21, 60B10}
\keywords{Polynomial heat flow, logarithmic potential, Gaussian norm transfer, projective normalization, Hamilton--Jacobi equation}
\begin{document}

\begin{abstract}
    Suppose $P_N$ is a sequence of polynomials of degree $N$ such that the empirical root measure of $P_N$ converges weakly to a compactly supported probability measure $\mu_0$. Let $m_0$ be the Cauchy transform of $\mu_0$. Let $Q_{N,t}$ be obtained from $P_N$ by applying the heat operator $\exp\{-t\partial_z^2/(2N)\}$. 
    
    Our first main result is a full verification of the Hall--Ho heat flow conjecture, as follows. Assume that $m_0$ is Lipschitz with constant $L$ and that $t$ is a complex number with $\vert t\vert<1/L$. Then the empirical root measure of $Q_{N,t}$ converges weakly to a probability measure $\mu_t$ given as the push-forward of $\mu_0$ under the ``transport map'' $T_t$ given by

    \[
    T_t(z)=z+tm_0(z).
    \]
We actually give two proofs of this result, one a Gaussian integration method and the second using a contour-integral approach. 

    Our second main result concerns the case in which $m_0$ is Lipschitz with constant $L$ but $\vert t\vert\ge 1/L$. In this case, we show that the empirical root measure of $Q_{N,t}$ converges to a compactly supported probability measure $\mu_t$ that is uniquely determined by the measure $\mu_0$, independent of the choice of approximating polynomials $P_N$.  We determine the log potential and Cauchy transform of $\mu_t$ in a neighborhood of infinity. 

    Our third main result concerns the case in which $\mu_0$ is an arbitrary compactly supported probability measure. In that case, there is a subsequence along which the empirical root measures of $Q_{N,t}$ converge weakly to a compactly supported probability measure $\mu_t$. We compute the log potential and Cauchy transform of $\mu_t$ near infinity by the same formula as in the Lipschitz case; in particular, the log potential and Cauchy transform near infinity are determined uniquely by $\mu_0$, independent of the choice of the subsequence. 

    We also consider a class of examples in which $\mu_0$ is radial for which we can compute the limiting root distribution $\mu_t$ of $Q_{N,t}$ explicitly, even though $\mu_t$ is not given as the push-forward of $\mu_0$ under the transport map. Finally, we identify conditions under which the limiting root distribution of $Q_{N,t}$ collapses to a semicircular distribution for large $t$. 
\end{abstract}

\maketitle
\tableofcontents

\section{Introduction}
\subsection{Heat flow on polynomials}
We study the heat flow on polynomials, normalized as follows. 
\begin{definition}\label{def:heat}
    For a polynomial $P_N$ of degree $N$, the heat flow operator $\mathcal H_{N,t}$ applied to $P_N$ is defined as
    \begin{equation*}
  \left(  \mathcal H_{N,t}P_N\right)(z)=\exp\!\left(-\frac{t}{2N}\partial_z^2\right)P_N(z),
      \end{equation*}
where the exponential is defined as a terminating power series. Here $t$ is an arbitrary complex number. 
\end{definition}
Note that we scale the time in the heat flow by $1/N$, where $N$ is the degree of the polynomial. This scaling allows the time-evolution of the roots to have a reasonable limit as $N\rightarrow\infty$. 

If $t$ is real and positive, the operator $\mathcal H_{N,t}$ is what is usually called the backward heat operator. The backward heat operator preserves the set of polynomials with all real roots and the time-evolution of the large-$N$ root distribution has been computed by Voit and Woerner \cite{VoitWoerner2022} and Kabluchko \cite{Kabluchko2025} as the free additive convolution of the initial root distribution with a semicircular measure of variance $t$.  (Voit and Woerner do not mention the heat equation explicitly, but the dynamics of points they consider in the type-$A$ case \emph{is} precisely the dynamics of the roots of a polynomial under the heat flow.) 

In the case of complex roots and general values of $t\in\mathbb C$, Hall and Ho made a conjecture \cite[Conjecture 1.4]{HallHo2025} describing the limiting root distribution if the initial root distribution is sufficiently regular and $\vert t\vert$ is small enough. Although Conjecture 1.4 in \cite{HallHo2025} was motivated by examples from random matrix theory \cite[Section 2]{HallHo2025}, the conjecture applies to general polynomials, which need not be characteristic polynomials of random matrices. Special cases of the Hall--Ho conjecture were verified by Hall, Ho, Jalowy, and Kabluchko \cite{HHJK2025} for random polynomials with independent coefficients, by Assiotis \cite{Assiotis2026} for characteristic polynomials of elliptic random matrices, by Jalowy \cite{Jalowy2026}  for random polynomials with i.i.d. roots, and by Vu \cite{VuProjective2026} for deterministic polynomials whose limiting root distribution is uniform on an ellipse.

Shortly before this paper was posted on the arXiv, Julius Chandler posted an AI-generated preprint \cite{hexagon:2612.02246v1} which claims to proves the Hall--Ho conjecture\footnote{Chandler's paper appeared on Hexagon on December 15, 2026, while this paper appeared on the arXiv on December 23, 2026.}. The methods of \cite{hexagon:2612.02246v1} bear some resemblance to the contour-integral method we use in Section \ref{sec:globalproof}, with the difference that \cite{hexagon:2612.02246v1} uses contour integration to study the problem of repeated differentiation and then reduces the heat flow problem to that of repeated differentiation. Our paper establishes several additional results that are not addressed in \cite{hexagon:2612.02246v1}.

In the present paper, we establish the conjecture in \cite[Conjecture 1.4]{HallHo2025} in full generality; see Theorem \ref{thm:main}. Our main tool is the Gaussian norm transfer result of Assiotis, which states that the $L^2$ norm of a heat-evolved polynomial with respect to \emph{one} Gaussian measure is equal to the $L^2$ norm of the original polynomial with respect to a \emph{different} Gaussian measure. (This result can be viewed as a special case of the unitarity of the Segal--Bargmann transform of Driver--Hall--Kemp \cite{DriverHallKemp2020}.) 

We also prove a universality result for the limiting root distribution for \emph{all} $t\in\mathbb C$, under a regularity assumption on the initial root distribution. See Theorem \ref{thm:alltime-main}. This part of the paper uses a contour-integration method independent of the Gaussian integration method discussed in the previous paragraph. This approach actually gives a second proof of the heat-flow conjecture (Section \ref{ss:independent-proof}). 

\subsection{Main results}
We now state our first main result. For a polynomial $P_N$ of degree $N$, let $\nu_{P_N}$ be its empirical root measure. We use the notation $Q_{N,t}$ for the heat-evolved polynomial:
\begin{equation}\label{eq:heat}
 Q_{N,t}=\Ht_{N,t}P_N
 :=\exp\!\left(-\frac{t}{2N}\partial_z^2\right)P_N,
 \qquad t\in\C.
\end{equation}
If $\mu$ is a compactly supported probability measure, we normalize its log potential $S_\mu$ as:
\begin{equation}\label{eq:potential}
 S_\mu(z)=\int_\C\log(|z-w|^2)\dd\mu(w),
\end{equation}
following the convention in HH. We then define the Cauchy transform $m_\mu$ as
\[
 m_\mu(z)=\int_\C\frac{1}{z-w}\dd\mu(w).
\]
Then $\partial_z S_\mu=m_\mu$ and the measure $\mu$ may be recovered from $m_\mu$ as $\mu=(1/\pi)\partial_{\bar z}m_\mu$. 

\begin{definition}\label{hatPoly.def}
    Suppose $P_N$ are monic polynomials such that the empirical root measure $\nu_{P_N}$ converges weakly to a compactly supported probability measure $\mu_0$, and let $\lambda_{N,j}$ be the roots of $P_N$.  Choose once and for all $R>1$ with $\supp\mu_0\subset B(0,R)$ and define
\begin{equation}\label{eq:normalization}
 A_N=\prod_{|\lambda_{N,j}|>R}(1+|\lambda_{N,j}|),
 \qquad \widehat P_N=\frac{1}{A_N}P_N,
 \qquad \widehat Q_{N,t}=\frac{1}{A_N}Q_{N,t}.
\end{equation}
Note that the normalization constant in the definition of $\widehat Q_N$ is defined in terms of the roots of $P_N$, not the roots of $Q_N$. 
\end{definition}
The choice of the normalization constant in the definition of $\widehat P_N$ is motivated by Lemma \ref{lem:projective}, which states that $(1/N)\log(\vert \widehat P_N\vert^2)$ converges to the log potential of $\mu_0$. 
The next theorem identifies the large-$N$ limit of the empirical root measure of $Q_N$ under conditions that guarantee invertibility of the transport map $T_t$ in Definition \ref{def:transportAndDisk}.

\begin{definition}\label{def:transportAndDisk}
If $P_N$ are polynomials of degree $N$ such that the empirical root measures $\nu_{P_N}$ converge weakly to a compactly supported probability measure $\mu_0$, we use the notation
\[
m_0=m_{\mu_0}.
\]
Then for all $t\in\mathbb C$, we define a \textbf{transport map} $T_t:\mathbb C\rightarrow\mathbb C$ by
 \[
 T_t(z)=z+tm_0(z).
 \]
\end{definition}

Our first main result records what we can conclude under the minimal assumption that the empirical root measures $\nu_{P_N}$ converge weakly to a compactly supported probability measure $\mu_0$. In this case, we do not obtain a unique weak limit to the empirical root measures $\nu_{Q_{N,t}}$. We do, however, obtain subsequential limits and a formula that uniquely determines the log potential of the limit near infinity, independent of the choice of subsequence. 

\begin{theorem}[Global subsequential compactness without regularity]\label{thm:globalcompact}
Assume only that $\nu_{P_N}$ converges weakly to $\mu_0$, where $\mu_0$ is a compactly supported probability measure. For every $t\in\C$, there is a closed disk $E_t$, depending only on $t$ and $\mu_0$, such that the following results hold. Every subsequence of the functions
\begin{equation*}
u_{N,t}=\frac 1N \log( \vert \widehat Q_{N,t}\vert^2)
\end{equation*}
has a further subsequence converging in $L^1_{\operatorname{loc}}$ to a subharmonic function $u_t\not\equiv -\infty$. Along this further subsequence, $\nu_{Q_{N,t}}$ converges weakly to a probability measure $\mu_t$ supported in $E_t$, and $u_t$ is the log potential of $\mu_t$. .

All such subsequential potentials $u_t$ agree outside $E_t$. Let $W_t(z)=z+O(1/z)$ denote the exterior inverse branch of the transport map $T_t(w)= w+t m_0(w)$. Then, for $z\notin E_t$, we have
\begin{align}
 u_t(z)&=S_0(W_t(z))+\operatorname{Re}\!\big(t m_0(W_t(z))^2\big)\label{eq:exteriorpotential},\\
\partial_z u_t(z)&=m_0(W_t(z)).\label{eq:exteriorCauchy}
\end{align}
The same compactness and exterior identification hold along any sequence of times $t_N\to t$.
\end{theorem}

Our next result assumes that the Cauchy transform $m_0$ of $\mu_0$ is globally Lipschitz with constant $L$. In this case, for $\vert t\vert <1/L$, we obtain a unique weak limit $\mu_t$ of the empirical root measures $\nu_{Q_{N,t}}$, given explicitly as $\mu_t=(T_t)_\#\mu_0$. This result, fully confirms the additive Hall--Ho heat-flow conjecture \cite[Conjecture 1.4]{HallHo2025}. 

We let $D_L$ denote the disk given by
\[
D_L=\{z:\vert z\vert<1/L\}.
\]

\begin{figure}
    \centering
    \includegraphics[width=0.9\linewidth]{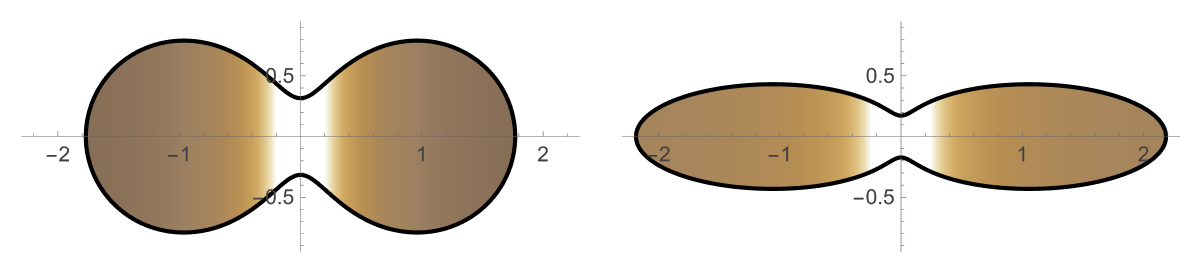}
    \caption{The measures $\mu_0$ (left) and $\mu_t$ (right) in Example \ref{ex:xPlusElliptic}}, with $s=1.1$,  $x$ self-adjoint with law $(\delta_1+\delta_{-1})/2$, and $t=1/2$ 
    \label{fig:elliptic}
\end{figure}

\begin{theorem}[Deterministic universality for $\vert t\vert<1/L$]\label{thm:main}
Let $P_N$ be polynomials of degree $N$ such that $\nu_{P_N}$ converge weakly to a compactly supported probability measure $\mu_0$ with Cauchy transform $m_0$. Assume further that $m_0$ is Lipschitz with constant $L$. Let $Q_{N,t}$ be the associated heat-evolved polynomials as in \eqref{eq:heat}. Then for all $t\in\mathbb C$ in the disk
\[
D_L=\{z:\vert z\vert<1/L\},
\]
 the empirical root measures $\nu_{Q_{N,t}}$ converge weakly to a compactly supported probability measure $\mu_t$ given by
\begin{equation}\label{eq:weak-main}
\mu_t=(T_t)_{\#}\mu_0,
\end{equation}
where $(T_t)_\#$ denotes push-forward under the transport map $T_t$. The map $T_t$ is an orientation-preserving bi-Lipschitz homeomorphism of $\C$. The measure $\mu_t$ has a bounded density. Its Cauchy transform $m_t$ and logarithmic potential $S_t$ satisfy
\begin{align}
 S_t(T_t(w))&=S_0(w)+\operatorname{Re}\!\big(t m_0(w)^2\big)\label{eq:action-main}\\
 m_t(T_t(w))&=m_0(w).\label{eq:cauchy-main}
\end{align}
The potential $S_t(z)$ is $C^1$ jointly in $(t,z)$ and satisfies the PDE
\begin{equation}
     \partial_t S_t(z)=-\frac12\big(\partial_z S_t(z)\big)^2,\label{eq:HJ-main}
\end{equation}
where $\partial_t$ and $\partial_z$ are the Wirtinger derivatives (or Cauchy--Riemann operators) with respect to the complex variables $t$ and $z$. 

The potential $S_t(z)$ is locally $C^{1,1}$ in $(t,z)$, and has globally Lipschitz spatial gradient for each $t\in D_L$. More precisely,
\begin{equation}\label{eq:lip-main}
 \Lip(m_t)\le\frac{L}{1-|t|L}.
\end{equation}

For every compact $K\Subset D_L$, convergence in \eqref{eq:weak-main} is uniform for $t\in K$ in a bounded-Lipschitz metric. If $P_N$ is normalized to be monic and $\widehat Q_{N,t}$ is as in Definition \ref{hatPoly.def}, we have
\begin{equation}\label{eq:W1p}
 \sup_{t\in K}\left\|N^{-1}\log|\widehat Q_{N,t}|^2-S_t\right\|_{W^{1,p}(B)}\longrightarrow0
\end{equation}
for every bounded disk $B$ and $1\le p<2$. We give a proof independent of the all-time universality result in Theorem \ref{thm:alltime-main}. 
\end{theorem}
We emphasize that in Theorems \ref{thm:globalcompact} and \ref{thm:main}
,  we assume only that the empirical root measures $\nu_{P_{N}}$ converge weakly to $\mu_0$. Thus, for example, repeated zeros of $P_N$ are allowed and no assumption is made on the size of the largest root of $P_N$. 
\begin{remark}
    We actually give two proofs of Theorem \ref{thm:main}, one using a Gaussian integration method (Section \ref{sec:smallt}) and one using a contour-integration approach (Section \ref{ss:independent-proof}). 
\end{remark}
\begin{remark}
    The results of Theorem \ref{thm:main} can be extended to a (possibly) large set of $t$ values as follows. Let $\mathcal R$ denote the set of $t\in \mathbb C$ for which $T_t$ is injective with a globally Lipschitz inverse and let $\mathcal R_0$ be the connected component of $\mathcal R$ containing 0. Then the results of Theorem \ref{thm:main} remain valid for all $t\in\mathcal R_0$. See Proposition \ref{prop:continuation}. (But the results of the theorem can certainly fail for $t\in \mathcal R$ that are not in $\mathcal R_0$.) 
\end{remark}
\begin{remark}
    The arguments in Section 3 of \cite{HallHo2025} suggest that for large $N$, the individual roots of $P_N$ move approximately along curves of the form $z(t)=T_t(z_0)$. (See, specifically, \cite[Idea 3.3]{HallHo2025}.) We emphasize, however, that such a result does not follow from the push-forward result in \eqref{eq:weak-main}. 
\end{remark}
\begin{remark}
    Although the pushed-forward measure $(T_t)_\#\mu_0$ is well defined for all $t\in\mathbb C$, the claim that $\nu_{Q_{N,t}}$ converges to $(T_t)_\#\mu_0$ definitely does not hold for all $t$, as the following example will show. 
\end{remark} \begin{example}[Circular case]\label{ex:circular}
    Suppose $\mu_0$ is the uniform probability measure on the unit disk. Then $m_0$ may be computed as
    \[
    m_0(z)=\left\{\begin{matrix}\bar z & \vert z\vert\le 1\\ 1/z & \vert z\vert>1\end{matrix}\right..
    \]
    The Lipschitz constant for $m_0$ is easily seen to be 1. Since $\mu_0$ is supported on the set where $\vert z\vert\le 1$, \eqref{eq:weak-main} tells us that, for $\vert t\vert<1$, we may compute $\mu_t$ by pushing forward $\mu_0$ under the map $z\mapsto z+t\bar z$, for $\vert t\vert<1$. If $t=\vert t\vert e^{i\theta}$ with $\vert t \vert <1$, then $\mu_t$ is uniform on the ellipse with semi-axes $1+\vert t\vert$ and $1-\vert t\vert$, rotated by angle $\theta/2$. When $\vert t\vert=1$, the measure $\mu_t$ collapses to a semicircular distribution on the interval $[-2,2]$, rotated by angle $\theta/2$. 

   Meanwhile, Corollary \ref{cor:collapsewindow} will show that for all $t$ with $\vert t\vert>1$, the empirical root distribution of $Q_{N,t}$ converges weakly to the semicircular measure on the interval $[-2\sqrt{\vert t\vert},2\sqrt{\vert t\vert}]$, rotated by angle $\theta/2$. 

   Note that the pushed-forward measure $(T_t)_{\#}\mu_0$ is well defined for all $t\in\mathbb C$ and is uniform on some ellipse, except when $\vert t\vert=1$. Nevertheless, the limiting root distribution of $Q_{N,t}$ is only equal to $(T_t)_{\#}\mu_0$ when $\vert t\vert\le 1$. 
\end{example}
The following example from free probability is one of the cases that motivated the development of the heat flow conjecture. See \cite[Section 2]{HallHo2025}, as well as the papers \cite{HoZhong2022} of Ho and Zhong and \cite{Zhong} of Zhong.  When $x=0$ and $s=1$, Example \ref{ex:xPlusElliptic} reduces to the setting of Example \ref{ex:circular}.
\begin{example}[Deformed circular case]\label{ex:xPlusElliptic}
    Suppose $x$, $a$, and $b$ are elements in a tracial von Neumann algebra $(\mathcal A,\tau)$, where $a$ and $b$ are standard semicircular elements, $x$ is arbitrary, and the three elements are freely independent. Take $\mu_0$ to be the Brown measure of 
\begin{equation}\label{xab}
x+\,\sqrt{s/2}\,a+i\,\sqrt{s/2}\,b,\quad s>0. 
\end{equation}
Assume that the Cauchy transform of $\mu_0$ is globally Lipschitz. Then for sufficiently small real values of $t$, the measure $\mu_t$ is the Brown measure of
\begin{equation}\label{xabt}
x+\sqrt{(s+t)/2}\,a+i\sqrt{(s-t)/2}\,b.
\end{equation}
More generally, for sufficiently small complex values of $t$, the measure $\mu_t$ is the Brown measure of $x+\gamma$, where $\gamma$ is an elliptic element with $\tau(\gamma^*\gamma)=s$ and $\tau(\gamma^2)=t$. See Figure \ref{fig:elliptic}. 

Although, in this example, it is natural to take $P_N$ to be the characteristic polynomial of a random matrix approximating $x+\sqrt{s/2}\,a+i\sqrt{s/2}\,b$, our results do not require this. 
\end{example}
There are many cases in which the Brown measure of the element in \eqref{xab} is Lipschitz. Suppose, for example, that $x$ is self-adjoint and $\int_{\mathbb R}1/(u-v)^2\,d\mu_x(v)=\infty$ for every $v$ in the support of the law $\mu_x$ of $x$. (This condition will hold, for instance, if the support of $\mu_x$ is an interval and $\mu_x$ has a positive density on the interior of the interval that does not tend to zero too rapidly at the ends.) Then for all but a discrete set of $s\in(0,\infty)$, the support of the Brown measure of the element in \eqref{xab} will be a compact domain with a smooth boundary and the density of the Brown measure will be smooth in this domain. (The assumption on $x$ guarantees that the spectrum of $x$ is in the domain $\Lambda_s$ in \cite[Eq. (3.15)]{HoZhong2022}. In that case, the boundary of $\Lambda_s$ is the set $\{T(z)=s\}$ for an analytic function $T$ \cite[Eq. (3.14)]{HoZhong2022} that tends to infinity at infinity---and the support of the Brown measure of \eqref{xab} is \cite[Theorem 3.13]{HoZhong2022} the closure of $\Lambda_s$.) See also the discussion in Section 2.1 of the paper \cite{ErdosJi} of Erd\H os and Ji.
\begin{proof}[Verification of Example \ref{ex:xPlusElliptic}]
    The transport map $T_t$ in Definition \ref{def:transportAndDisk} coincides with the map in Theorem D of Zhong's paper \cite{Zhong}. Thus, by \cite[Theorem C]{Zhong}, the pushed-forward measure $(T_t)_\#\mu_0$ is the Brown measure of the element in \eqref{xabt}. (The parameters $t$ and $\gamma$ in \cite{Zhong} correspond to $s$ and $t$, respectively, here.)
\end{proof}

Our third main result considers the case in which the initial measure $\mu_0$ has a Lipschitz Cauchy transform but the time $t$ is arbitrary. 

\begin{theorem}[All-time deterministic universality]\label{thm:alltime-main}
If $m_0$ is globally Lipschitz, then for every $t\in\C$ there is a compactly supported probability measure $\mu_t$, determined only by $\mu_0$, such that
\begin{equation}\label{eq:global-convergence}
 \nu_{Q_{N,t}}\weakto\mu_t.
\end{equation}
Convergence is uniform on compact time sets in a bounded-Lipschitz metric. If $S_t=S_{\mu_t}$, then for every compact $K\subset\C$, bounded disk $B$, and $1\le p<2$,
\begin{equation}\label{eq:global-W1p}
 \sup_{t\in K}\left\|N^{-1}\log|\widehat Q_{N,t}|^2-S_t\right\|_{W^{1,p}(B)}\longrightarrow0.
\end{equation}

For $t\ne0$, the limiting potential is given by the contour minimum--maximum \eqref{eq:minmax-definition}--\eqref{eq:global-minmax-potential}. Its half-potential is globally $\|m_0\|_\infty$-Lipschitz; in particular, $\mu_t$ has no atoms. 
\end{theorem}
We mention again that the convergence assumption on the roots of the initial polynomials is only that $\nu_{P_N}$ converges weakly to $\mu_0$. 
The proof of the all-time assertion is given in Section~\ref{sec:globalproof}.
\begin{remark}\label{rem:nonuniqueness}
    The result of Theorem \ref{thm:alltime-main} will not hold if the assumption that $m_0$ is Lipschitz is simply omitted. In \cite[Proposition 8.4]{HHJK2025}, for example, the limit of $\nu_{Q_{N,t}}$ is computed when $P_N(z)=z^N-1$, in which case, $\mu_0$ is the uniform measure on the unit circle. But if $\tilde P_N$ are random polynomials with i.i.d. coefficients (the ``Kac polynomials), then $\nu_{P_N}$ again converges weakly to the uniform probability measure on the unit circle. But the measures $\nu_{\tilde Q_{N,t}}$ converge in probability to a measure described in \cite[Theorem 2.6]{HHJK2025}, which is quite different (at least for small $t$) from the weak limit of $\nu_{Q_{N,t}}$. Compare the first image in \cite[Figure 1]{HHJK2025} to \cite[Figure 3]{HHJK2025}.

    On the other hand, it is reasonable to believe that universality of the limit measure $\mu_t$ could hold under weaker assumptions on $\mu_0$, for example, if $\mu_0$ is absolutely continuous with respect to the Lebesgue measure on the plane. 
\end{remark}

\subsection{Proof structure}
The short-time deterministic result in Theorem \ref{thm:main} is proved using the Gaussian integration technique introduced by Assiotis \cite{Assiotis2026}, which in turn can be understood as a consequence of the complex-time Segal--Bargmann transform of \cite{DriverHallKemp2020}. Proposition 2.1 in \cite{Assiotis2026} states that the $L^2$ norm of a heat-evolved polynomial with respect to \emph{one} Gaussian measure equals the $L^2$ norm of the original polynomial with respect to a \emph{different} Gaussian measure. Meanwhile, the large-$N$ asymptotics of these norms can be computed as a supremum involving the log potential of the limiting root distribution. The norm identity of Assiotis then allows us to relate the log potential of the limiting root distribution of the heat-evolved polynomial to the log potential of the limiting root distribution of the original polynomial. 

Additional results about the limiting root distribution of the heat-evolved polynomials are obtained by the Gaussian integration method in Sections \ref{sec:nonuniformRadial} and \ref{collapse.sec}. In Section \ref{sec:nonuniformRadial}, we identify a class of  nonuniform radial examples for which we can compute the limiting root distribution of $Q_{N,t}$ for all times, even though this limiting root distribution is not given globally by push-forward under $T_t$. Then in Section \ref{collapse.sec}, we identify a condition that guarantees collapse of the limiting root distribution of $Q_{N,t}$ to a semicircular measure whenever $\vert t\vert$ is sufficiently large. 

Meanwhile, Section \ref{sec:globalproof} establishes universality for all times using a contour integration method. 

\subsection{Relation to the original conjecture and to prior work}\label{ss:PriorWork}
Hall--Ho use the forward convention $\exp(\tau\partial_z^2/(2N))$ \cite{HallHo2025}. Thus $\tau=-t$, and our formulas become
\begin{equation}\label{eq:HH-convention}
 \mu^{\rm HH}_\tau=(w\mapsto w-\tau m_0(w))_{\#}\mu_0,
 \qquad
 \partial_\tau S^{\rm HH}_\tau=\frac12(\partial_z S^{\rm HH}_\tau)^2
 \quad (|\tau|L<1).
\end{equation}
These are the two numbered, short-time assertions of their Conjecture~1.4. The sentence preceding them predicts convergence to a compactly supported limiting probability measure for \emph{every} $\tau\in\C$. Theorem~\ref{thm:alltime-main} supplies that all-time assertion, and Theorem~\ref{thm:main} supplies the required short-time formulas. The two statements together address the additive polynomial Conjecture~1.4 under its initial regularity assumption. We do not address the multiplicative case of the heat flow conjecture given in \cite[Conjecture 6.10]{HallHo2025}.

Prior rigorous results on the (additive) heat flow conjecture are as follows. First, Hall, Ho, Jalowy, and Kabluchko obtain rigorous small-time results for random polynomials with independent coefficients, of the type studied by Kabluchko and Zaporozhets \cite{KabluchkoZaporozhets2014}. In this case, the initial root distribution $\mu_0$ is necessarily radial. Second, Assiotis \cite{Assiotis2026} established rigorous results for the characteristic polynomials of Gaussian elliptic random matrices, motivated by the random matrix setting of \cite[Section 2]{HallHo2025}. Assiotis introduced the Gaussian integration method which we also use in the present paper. Third, Jalowy \cite{Jalowy2026} verified the heat flow conjecture for random polynomials with i.i.d. roots. In this case, the initial root distribution $\mu_0$ is arbitrary and the roots of the polynomial are assumed to be i.i.d. samples from $\mu_0$. Fourth, Vu \cite{VuProjective2026} established the heat flow conjecture for deterministic polynomials for which the limiting root distribution $\mu_0$ is uniform on a disk or ellipse. Fifth, the AI-generated preprint of Chandler \cite{hexagon:2612.02246v1} claims to establishes the full heat-flow conjecture. Finally, the paper \cite{VuProjective2026} of Vu uses the Gaussian integration method to extend the results of Assiotis \cite{Assiotis2026} to the case where the initial measure $\mu_0$ is elliptic but where the polynomials $P_N$ do not have to be characteristic polynomials of random matrices. 

We also mention the work of H\"ofert--Jalowy--Kabluchko \cite{HJK2026}, which establishes all-time convergence for high powers of a fixed polynomial, using contour selection and the classical saddle-point method \cite[Theorem~2.1 and Section~3]{HJK2026}. This result is not directly related to the heat flow conjecture of \cite{HallHo2025}, in that the limiting root distribution of the initial polynomials is supported on a finite set, so the limiting root distribution of the heat-evolved polynomials will not be given by a push-forward result. 

\section{A local limit result}
\label{sec:local}
In this section, we establish a local formula relating the log potential of a subsequential limit of the empirical root measures $\nu_{Q_{N,t}}$ to the log potential of the limit of the empirical root measures $\nu_{P_N}$. Throughout this section, subharmonic functions are always taken in their upper-semicontinuous versions.
\subsection{Statement of results}

\begin{definition}For a positive definite real $2\times2$ matrix $\Sigma$ and a vector $a\in\R^2\simeq\C$, define a quadratic polynomial $F_{\Sigma,a}$ and a Gaussian measure $\gamma_{N,\Sigma,a}$ by
\begin{align}
 F_{\Sigma,a}(z)&=\frac12\langle(z-a),\Sigma^{-1}(z-a)\rangle,\label{FSigma}\\
 \dd\gamma_{N,\Sigma,a}(z)&=\frac{N}{2\pi\sqrt{\det\Sigma}}
 e^{-NF_{\Sigma,a}(z)}\dd A(z).\label{eq:gaussian}
\end{align}
Thus, $\gamma_{N,\Sigma,a}$ is the Gaussian measure on $\mathbb R^2$ with mean $a$ and covariance $\Sigma/N$. \end{definition}
For $t=\alpha+i\beta$, put
\begin{equation}\label{eq:Dmatrix}
 D_t=\frac12\begin{pmatrix}\alpha&\beta\\\beta&-\alpha\end{pmatrix}.
\end{equation}
It has trace zero and eigenvalues $\pm|t|/2$.

We now introduce a key tool, first used by Assiotis \cite[Proposition 2.1]{Assiotis2026} to study heat flow on the characteristic polynomials of Gaussian elliptic random matrices. 
\begin{proposition}[Gaussian norm transfer]\label{prop:transfer}
Fix a positive-definite matrix $\Sigma_0$. Assume that the matrix $\Sigma_t:=\Sigma_0+D_t>0$ is also positive definite. Then for every polynomial $P$, every $a\in\C$, and every $N\ge1$, we have
\begin{equation}\label{eq:transfer}
 \int_\C|\Ht_{N,t}P|^2\dd\gamma_{N,\Sigma_t,a}
 =\int_\C|P|^2\dd\gamma_{N,\Sigma_0,a},
\end{equation}
where $\mathcal H_{N,t}$ is the heat flow defined in \eqref{eq:heat}.
\end{proposition}
As explained in the proof of Proposition 2.1 in \cite{Assiotis2026}, the result follows from the unitarity of the complex-time Segal--Bargmann transform of Driver--Hall--Kemp \cite[Theorem~1.6]{DriverHallKemp2020}. More precisely, the heat flow operator $\mathcal H_{N,t}$ can be viewed as the inverse of the Segal--Bargmann transform with one parameter composed with the Segal--Bargmann transform with a different parameter. This composite map is then unitary from the space of $L^2$ holomorphic functions with respect to $\gamma_{N,\Sigma_0,a}$ onto the space of $L^2$ holomorphic functions with respect to $\gamma_{N,\Sigma_t,a}$.

\begin{proposition}[Norm asymptotics for initial and heat-evolved polynomials]\label{prop:NormAsyptotics2}
Let $P_N$ be a sequence of monic polynomials and assume that $\nu_{P_N}$ converges to $\mu_0$ weakly as $N\rightarrow\infty$, where $\mu_0$ is a compactly supported probability measure. Fix $t\in\mathbb C$, let $Q_{N,t}$ be as in \eqref{eq:heat}, let $\widehat P_N$ and $\widehat Q_{N,t}$ be as in \eqref{eq:normalization}, and let $S_0$ be the log potential of $\mu_0$.  Finally, fix a positive matrix $\Sigma_0$ such that
    \[
    \Sigma_t:=\Sigma_0+D_t 
    \]
is again positive, where $D_t$ is as in \eqref{eq:Dmatrix}. 
    
    Then for every $a\in\C$, we have
\begin{equation}\label{eq:Jv}
 \lim_{N\rightarrow\infty}\frac 1N\log\int_{\mathbb C}\vert\widehat P_N\vert^2\,d\gamma_{N,\Sigma_0,a}= J_{\Sigma_0}(a),
\end{equation}
where
\begin{equation}\label{JSigma0def}
J_{\Sigma_0}(a)=\sup_z\{S_0(z)-F_{\Sigma_0,a}(z)\}.
\end{equation}
If we define subharmonic functions $u_{N,t}$ as
 \[
    u_{N,t}=\frac 1N\log\vert\widehat Q_{N,t}\vert^2,
\]
then every subsequence of $u_{N,t}$ has a further subsequence converging in $L^1_{\operatorname{loc}}$ to a subharmonic function $u_t\not\equiv-\infty$. Along this subsequence, we have, on the one hand
\begin{equation}\label{eq:QlimJ}
 \lim_{N\rightarrow\infty}\frac 1N\log\int_{\mathbb C}\vert\widehat Q_{N,t}\vert^2\,d\gamma_{N,\Sigma_t,a}= J_{\Sigma_0}(a),
\end{equation}
and, on the other hand,
\begin{equation}\label{eq:JvQ}
 \lim_{N\rightarrow\infty}\frac 1N\log\int_{\mathbb C}\vert\widehat Q_{N,t}\vert^2\,d\gamma_{N,\Sigma_t,a}= \sup_z\{u_t(z)-F_{\Sigma_t,a}(z)\}.
\end{equation}
Thus, we have
\begin{equation}\label{eq:DoubleEquals}
\sup_z\{S_0(z)-F_{\Sigma_0,a}(z)\}=J_{\Sigma_0}(a)=\sup_z\{u_t(z)-F_{\Sigma_t,a}(z)\}.
\end{equation}

\end{proposition}
Note that once $\Sigma_0>0$ is fixed, the assumption that $\Sigma_t=\Sigma_0+D_t$ is also positive constrains how big $t$ can be. 
\begin{remark}\label{rem:legendre}
    If $u$ is a function and $F_{\Sigma,a}$ is as in \eqref{FSigma} for some positive matrix $\Sigma$ and $a\in\mathbb C$, then the function
    \[
    J(a):=\sup_z\{u(z)-F_{\Sigma,a}(z)\}
    \]
can be computed as
    \begin{align*}
    J(a)&=-\frac 12\langle a,\Sigma^{-1}a\rangle+\sup_z\left\{u(z)-\frac 12\langle z,\Sigma^{-1}z\rangle+\langle a,\Sigma^{-1}z\rangle\right\}\\
    &=-\frac 12\langle a,\Sigma^{-1}a\rangle+h_\Sigma^*(a),
    \end{align*}
    where 
    \[
    h_\Sigma(z)=\frac 12\langle z,\Sigma^{-1}z\rangle-u(z),
    \]and where $h_\Sigma^*$ is the Legendre transform of $h_\Sigma$ with respect to the inner product $\langle\cdot,\Sigma^{-1}\cdot\rangle$:
    \[
    h_\Sigma^*(a)=\sup_z \{\langle a,\Sigma^{-1} z\rangle-h_\Sigma(z)\}.
    \]
This Legendre--Fenchel transform is defined even when
$h_\Sigma$ is not convex. The function
$J(a)+\frac12\langle a,\Sigma^{-1}a\rangle=h_\Sigma^*(a)$ is convex,
since it is a supremum of affine functions of $a$. Note that we have two suprema of this sort in \eqref{eq:DoubleEquals}. Many of the arguments in this section draw on techniques from the theory of Legendre transforms.
\end{remark}

We are now ready to state a local result that relates the function $u_t$ in Proposition \ref{prop:NormAsyptotics2} to the log potential $S_0$ of $\mu_0$. See, specifically, \eqref{eq:local-action-contact} and \eqref{eq:local-cauchy-contact}, which are local versions of \eqref{eq:action-main} and \eqref{eq:cauchy-main} in Theorem \ref{thm:main}. 

We will eventually show that if the Cauchy transform $m_0$ of $\mu_0$ is Lipschitz with constant $L$ and $\vert t\vert <1/L$, then this local result becomes global, in the sense that every we obtain unique maximizers for \emph{every} $a\in\mathbb C$ and the maps $a\mapsto z_0(a)$ and $a\mapsto z_t(a)$ are both homeomorphisms of $\mathbb C$ to itself. In that case, the local formulas \eqref{eq:local-action-contact} and \eqref{eq:local-cauchy-contact} become the global results \eqref{eq:action-main} and \eqref{eq:cauchy-main}.

\begin{theorem}[Local transport from unique initial maximizers]
\label{thm:local-contacts}
Retain the setting of Proposition \ref{prop:NormAsyptotics2}, including the assumption that both $\Sigma_0$ and $\Sigma_t=\Sigma_0+D_t$ are positive matrices, where $D_t$ is as in \eqref{eq:Dmatrix}.

Let $U\subset\C$ be
open and suppose that, for every $a\in U$, the function
\[
 w\longmapsto S_0(w)-F_{\Sigma_0,a}(w)
\]
has a unique global maximizer $z_0(a)$. Then $J_{\Sigma_0}\in C^1(U)$, the set $\Omega_0=z_0(U)$ is open, and $z_0$ is a homeomorphism from $U$ onto $\Omega_0$. The potential $S_0$ is locally
$C^{1,1}$ on $\Omega_0$, and
\begin{equation}\label{eq:local-initial-gradient}
 \nabla S_0(z_0(a))=\nabla J_{\Sigma_0}(a).
\end{equation}

Now let $u_t\not\equiv -\infty$ be any subsequential limit in $L^1_{\operatorname{loc}}$ of the sequence $u_{N,t}$. Then for every $a\in U$, the function $u_t-F_{\Sigma_t,a}$ has a unique global maximizer $z_t(a)$ given by
\begin{equation}\label{eq:local-transport-contact}
 z_t(a)=T_t(z_0(a)),
\end{equation}
where $T_t$ is the transport in Definition \ref{def:transportAndDisk}. The map $z_t$ is a homeomorphism from $U$ onto an open set $\Omega_t=z_t(U)$, independent of the subsequential limit. On this set, $u_t$ is locally $C^{1,1}$ and satisfies
\begin{align}
 u_t(z_t(a))
 &=S_0(z_0(a))+\operatorname{Re}\!\big(t m_0(z_0(a))^2\big),
 \label{eq:local-action-contact}\\
 (\partial_z u_t)(z_t(a))&=m_0(z_0(a)).
 \label{eq:local-cauchy-contact}
\end{align}
In particular, all subsequential limits of the sequence $u_{N,t}$ agree on $\Omega_t$, and
$u_{N,t}$ converges in $L^1_{\loc}(\Omega_t)$ to this common limit.
\end{theorem}

\begin{remark}
By Theorem~\ref{thm:globalcompact}, $\Omega_0$ and $\Omega_t$ can be
chosen to contain neighborhoods of infinity.
\end{remark}
\begin{remark}
    If we make no assumptions on the limiting root distribution $\mu_0$ of the initial polynomials $P_N$, besides having compact support, then we cannot guarantee that the limiting root measure $\mu_t$ is unique, independent of the choice of subsequence. (See Remark \ref{rem:nonuniqueness}.) If, however, we assume that the Cauchy transform of $\mu_0$ is globally Lipschitz with constant $L$, Theorem \ref{thm:alltime-main} will guarantee that $\mu_t$ is unique for \emph{all} $t\in\mathbb C$. Furthermore, under this Lipschitz assumption, we obtain (Theorem \ref{thm:main}) the explicit formula $\mu_t=(T_t)_\#\mu_0$ for $\vert t\vert<1/L$. 
\end{remark}
\begin{remark}
    If we assume that the Cauchy transform of $\mu_0$ is Lipschitz, then results of Section \ref{sec:smallt} will show that the sets $U$, $\Omega_0=z_0(U)$, and $\Omega_t=z_t(U)$ are the whole complex plane, meaning that the results of Theorem \ref{thm:local-contacts} hold globally. 

    Meanwhile, in Section \ref{sec:nonuniformRadial}, we will consider a class of examples in which the set $\Omega_0$ fails to be dense in $\mathbb C$ (the complement of a closed disk) but in which $\Omega_t$ is a set of full Lebesgue measure (the complement of an interval in the real axis). In that case, \eqref{eq:local-action-contact} completely determines the log potential of the limiting measure $\mu_t$ in the distribution sense, and, thus, $\mu_t$ is uniquely---and explicitly---determined. 
\end{remark}

\subsection{Proof of norm asymptotics}

We first establish convergence of $(1/N)\log(\vert\widehat P_N\vert^2)$ to the log potential of $\mu_0$. 

\begin{lemma}[Convergence to the log potential of $\mu_0$]\label{lem:projective}
Suppose that $\{P_N\}_{N\ge 1}$ is a sequence of monic polynomials of degree $N$ and  $\nu_{P_N}$ converges weakly to $\mu_0$ which is a compactly supported probability measure. Let $\widehat P_N$ be the rescaled polynomials in \eqref{eq:normalization}. Then, one has
\begin{equation}\label{eq:initialL1}
 \frac{1}{N}\log|\widehat P_N|^2\longrightarrow S_0
 \quad\text{in }L^1_{\loc}(\mathbb{C}) \quad \text{as}\quad N\to \infty.
\end{equation}
\end{lemma}
\begin{proof}
Observe that we have only $o(N)$ zeros lie outside the ball $B(0,R)$. The functions
\begin{equation*}
 \log|z-\lambda|-\log(1+|\lambda|),\qquad |\lambda|>R,
\end{equation*}
are uniformly bounded in $L^1(B)$ for any fixed compact sets $B$. This follows by translation continuity of the logarithmic kernel for bounded $\lambda$, and by uniform convergence to $0$ on $B$ as $|\lambda|\to\infty$. Their normalized sum therefore tends to zero. The remaining roots lie in a fixed disk; weak convergence and continuity of the map $\lambda\mapsto\log|\,\cdot-\lambda|$ into $L^1(B)$ give \eqref{eq:initialL1}.

\end{proof}

\begin{remark}\label{rem:counterexample}
In general, we cannot replace $\widehat P_N$ by the monic polynomial $P_N$ in \eqref{eq:initialL1}. We consider $P_N(z)=(z-e^{\alpha N})r_{N-1}(z)$, with $\alpha>0$ and $r_{N-1}$ have uniformly bounded roots and limiting zero measure $\mu_0$. Then $\nu_{P_N}$ still converges weakly to $\mu_0$ but
\begin{equation*}
 \lim_{N\to\infty}\frac1N\log|P_N|^2\longrightarrow S_0+2\alpha
 \quad\text{in }L^1_{\loc}.
\end{equation*}
\end{remark}
We refer to Subsection \ref{ss:monic} for conditions under which we can work directly with the monic polynomials $P_N$ rather than the rescaled polynomials $\widehat P_N$. 

Our aim is to establish a subharmonic version of Laplace's principle. In order to that, we need he following result.
\begin{lemma}[Moving-point upper bound and one-sided uniformity]\label{lem:hartogs}
Suppose that $u_N$ be subharmonic on an open set $\Omega$, and that $u_N\to u$ in $L^1_{\loc}(\Omega)$ as $N\to \infty$, where $u$ is a subharmonic function not identically $-\infty$. If $z_N\to z\in\Omega$, then one has
\begin{equation}\label{eq:moving-hartogs}
 \limsup_Nu_N(z_N)\le u(z).
\end{equation}
Furthermore, if $u\le V$ on a neighborhood of a compact set $K$, with $V$ continuous, then 
\begin{equation}\label{eq:uniformV}
u_N\le V+o(1)
\end{equation}
uniformly on $K$.
\end{lemma}
\begin{proof}
Fix $r>0$ with $\overline B(z,2r)\subset\Omega$. For $N$ sufficiently large, we have
\begin{equation*}
 u_N(z_N)
 \le \frac{1}{\pi r^2}\int_{B(z_N,r)}u_N\dd A
 \le \sup_{B(z,2r)}u
 +\frac{\|u_N-u\|_{L^1(B(z,2r))}}{\pi r^2}.
\end{equation*}
Now, by letting $N\to\infty$ and then $r\downarrow 0$, we get
\eqref{eq:moving-hartogs} by upper semicontinuity of $u$.

Applying \eqref{eq:moving-hartogs} to a convergent subsequence
of maximizers of $u_N-V$ on $K$ realizing the limsup gives
\[
 \limsup_{N\to\infty}\max_K(u_N-V)
 \le \max_K(u-V)\le0,
\]
which proves \eqref{eq:uniformV}.
\end{proof}
We now establish a Laplace principle for subharmonic functions. We recall that $F$ on $\mathbb R^2$, a real-valued quadratic polynomial, is positive definite if $F(z)\ge 0$ with the equality is attained at most one point. 
\begin{lemma}[Subharmonic Laplace principle]\label{lem:laplace}
Suppose $\{u_N\}_{N\ge 1}$ a sequence of subharmonic functions on $\mathbb{C}$ with $u_N\to u$ in $L^1_{\loc}$ as $N\to \infty$, $u\not\equiv-\infty$, and
\begin{equation}\label{eq:logbound}
 u_N(z)\le C+2\log(1+|z|).
\end{equation}
Let $F_N$ be real quadratic polynomials on $\R^2$ whose coefficients converge to the corresponding coefficients of $F$. Assume their quadratic parts are bounded below by a common positive-definite quadratic form. Then
\begin{equation}\label{eq:laplace}
 \lim\limits_{N\to\infty}\frac{1}{N}\log\int\limits_{\mathbb{C}} e^{N(u_N-F_N)}\dd A
 =\sup\limits_{z\in\mathbb{C}}\{u(z)-F(z)\}.
\end{equation}
\end{lemma}
\begin{proof}
Set $v_N=u_N-F_N$, $v=u-F$, and $S=\sup_\C v$.
By \eqref{eq:logbound} and uniform positive definiteness, we get
\begin{equation*}
 v_N(z)\le C_1-b|z|^2,\qquad b>0,
\end{equation*}
and the same bound holds for $v$ by disk averages.
In particular, $S$ is finite.

Since $u\le F+S$, Lemma~\ref{lem:hartogs} and local uniform
convergence of $F_N$ give $v_N\le S+o(1)$ on every compact set.
The quadratic bound extends this estimate to $\C$. Hence
\[
 \int_\C e^{Nv_N}\dd A
 \le e^{(N-1)(S+o(1))}
 \int_\C e^{C_1-b|z|^2}\dd A,
\]
which proves the upper bound.

Conversely, for every disk $B=B(z,r)$, Jensen's inequality gives
\[
 \liminf_{N\to\infty}\frac1N\log\int_\C e^{Nv_N}\dd A
 \ge \lim_{N\to\infty}
 \left(\frac{\log|B|}{N}+\frac1{|B|}\int_B v_N\dd A\right)
 =\frac1{|B|}\int_B v\dd A.
\]
Letting $r\downarrow0$ and taking the supremum over $z$
proves the reverse inequality.
\end{proof}

Before coming to the proof of Proposition \ref{prop:NormAsyptotics2}, we establish uniform logarithmic bounds on $\widehat Q_{N,t}$. 

\begin{lemma}
    If $X(z)=R+1+|z|$, then, for all $z,t\in\C$, we have
\begin{equation}\label{eq:globalbound}
 \frac1N\log|\widehat Q_{N,t}(z)|^2
 \le 2\log X(z)+\frac{|t|}{X(z)^2}
 \le 2\log X(z)+|t|.
\end{equation}
\end{lemma}
\begin{proof}
    Every normalized linear factor has leading coefficient of modulus at most one and constant coefficient of modulus at most $R$. The product rule consequently gives
\[
 |\widehat P_N^{(k)}(z)|\le\frac{N!}{(N-k)!}X(z)^{N-k}
 \le N^kX(z)^{N-k}.
\]
Substitution into the terminating heat series, we have
\[
 |\widehat Q_{N,t}(z)|\le X(z)^N
 \sum_{j\ge0}\frac{1}{j!}\left(\frac{|t|N}{2X(z)^2}\right)^j,
\]
which proves \eqref{eq:globalbound}.
\end{proof}

We now provide the proof the norm asymptotics in Proposition \ref{prop:NormAsyptotics2}. 
\begin{proof}[Proof of Proposition \ref{prop:NormAsyptotics2}]
The limit in \eqref{eq:Jv} follows from the convergence result in Lemma \ref{lem:projective} and the subharmonic Laplace principle in Lemma \ref{lem:laplace}. The convergence is locally uniform in $a$: for any $a_N\to a$ as $N\to \infty$, the
moving-quadratic version of the same Laplace principle applies to
$F_{\Sigma,a_N}$, and the limiting envelope is continuous.

For the heat-evolved polynomials, the formula \eqref{eq:QlimJ} follows immediately from \eqref{eq:Jv} and the norm-transfer result in Proposition \ref{prop:transfer}. Then the logarithmic upper bound
\eqref{eq:globalbound} gives local upper bounds for $u_{N,t}$.
The exact Gaussian norm identity \eqref{eq:transfer}, together with
the finite initial norm rate supplied by Lemma~\ref{lem:laplace}, rules
out convergence to $-\infty$ uniformly on compact sets: such convergence,
combined with the uniform Gaussian tail estimate, would force the norm
rate to tend to $-\infty$. Subharmonic compactness therefore supplies the
asserted subsequential limits. Applying Lemma~\ref{lem:laplace} on such
a subsequence gives \eqref{eq:JvQ}.

\end{proof}

\subsection{Proof of the local transport result}

We begin with a very brief outline of the argument. The starting point will be \eqref{eq:DoubleEquals}, which expresses the same function $J_{\Sigma_0}$ as two different suprema. We will then show that the existence of local maximizers is equivalent to the differentiability of $J_{\Sigma_0}$, with two different formulas \eqref{eq:uniquecontact} and \eqref{eq:contact-region-gradient} that involve the gradient of $J_{\Sigma_0}$. Unique maximizers in the first supremum in \eqref{eq:DoubleEquals} gives differentiability of $J_{\Sigma_0}$, which then gives unique maximizers for the second supremum in \eqref{eq:DoubleEquals}. Applying \eqref{eq:uniquecontact} to both suprema in \eqref{eq:DoubleEquals}, gives 
\[
z_0(a)-\Sigma_0\nabla J_{\Sigma_0}(a)=a=z_t(a)-\Sigma_t\nabla J_{\Sigma_0}(a).
\]
We then have
\begin{align*}
z_t(a)&=z_0(a)+(\Sigma_t-\Sigma_0)\nabla J_{\Sigma_0}(a)\\
&=z_0(a)+D_t(\nabla S_0)(z_0(a))\\
&=z_0(a)+t m_0(z_0(a)),
\end{align*}
where we used \eqref{eq:contact-region-gradient} in the second equality and direct calculation with the definition \eqref{eq:Dmatrix} of $D_t$ in the third equality. We will thus obtain the key identity $z_t(a)=T_t(z_0(a))$. 

Then, using \eqref{eq:contact-region-gradient} again, we will obtain
\[
\nabla u_t(z_t(a))=\nabla J_{\Sigma_0}(a)=\nabla S_0(z_0(a)),
\]
from which we get $m_t(z_t(a))=m_0(z_0(a))$. And we will get the desired formula for $u_t(z_t(a))$ by applying \eqref{eq:Recover_u} to both suprema in \eqref{eq:DoubleEquals}. 

We now turn to the details of the argument. We first establish a general result which implies that differentiability of the function $J_{\Sigma_0}$ in \eqref{JSigma0def} is locally equivalent to having unique maximizers.  

\begin{proposition}[Differentiability and unique maximizers]
\label{prop:DiffAndUniqueMax}
Let $u:\C\to[-\infty,\infty)$ be upper semicontinuous,($u\not\equiv-\infty$),  and of at most logarithmic upper
growth. Let $\Sigma$ be a real symmetric positive-definite
$2\times2$ matrix. For each $a\in\C$, define
\begin{equation}\label{eq:Jgeneral}
 J(a)=\sup_{z\in\C}\{u(z)-F_{\Sigma,a}(z)\}
\end{equation}
and let
\[
 M(a)=\operatorname*{arg\,max}_{z\in\C}
       \{u(z)-F_{\Sigma,a}(z)\}.
\]
Then $J$ is finite and locally Lipschitz on $\C$, and
$M(a)$ is nonempty and compact for every $a\in\C$.

Moreover,
\[
 J \text{ is differentiable at } a
 \quad\Longleftrightarrow\quad
 \#M(a)=1.
\]
If $M(a)=\{Z(a)\}$, then
\begin{align}
 Z(a)&=a+\Sigma\nabla J(a),
 \label{eq:uniquecontact}\\
 u(Z(a))&=J(a)+F_{\Sigma,a}(Z(a)).
 \label{eq:Recover_u}
\end{align}
Furthermore, for every open set $U\subset\C$,
\[
 J\in C^1(U)
 \quad\Longleftrightarrow\quad
 \#M(a)=1\quad\text{for all }a\in U.
\]
\end{proposition}

\begin{proof}
We give a direct proof of this special case of Danskin's
theorem \cite{Danskin1967}.

Fix $R>0$ and $z_*\in\C$ with $u(z_*)>-\infty$.
By the growth assumption and positive definiteness of $\Sigma$,
\[
 \lim_{|z|\to\infty}
 \sup_{|a|\le R}\{u(z)-F_{\Sigma,a}(z)\}=-\infty.
\]
Hence there exists $r>0$ such that
\[
 \sup_{\substack{|a|\le R\\|z|>r}}
 \{u(z)-F_{\Sigma,a}(z)\}
 <
 \inf_{|a|\le R}
 \{u(z_*)-F_{\Sigma,a}(z_*)\}.
\]
Using upper semicontinuity property, for every $|a|\le R$, we have
\begin{equation*}
 J(a)=\max_{|z|\le r}\{u(z)-F_{\Sigma,a}(z)\}
 \in\mathbb{R},
 \qquad
 \emptyset\ne M(a)\subset\overline B(0,r).
\end{equation*}
In particular, $M(a)$ is compact.

By Remark~\ref{rem:legendre},
\[
\begin{aligned}
 H(a)&:=J(a)+\frac12\langle a,\Sigma^{-1}a\rangle\\
 &=\sup_{z\in\C}
 \left\{u(z)-\frac12\langle z,\Sigma^{-1}z\rangle
 +\langle a,\Sigma^{-1}z\rangle\right\}.
\end{aligned}
\]
For any $z_a\in M(a)$ and $z_b\in M(b)$, we obtain
\begin{equation}\label{eq:envelope-bounds}
 \langle\Sigma^{-1}z_a,b-a\rangle
 \le H(b)-H(a)
 \le\langle\Sigma^{-1}z_b,b-a\rangle.
\end{equation}
Consequently,
\[
 |H(b)-H(a)|
 \le r\|\Sigma^{-1}\|\,|b-a|,
 \qquad |a|,|b|\le R.
\]
Thus $H$ and $J$ are locally Lipschitz on $\C$.

Suppose that $J$ is differentiable at $a$.
Taking $b=a\pm tv$ in the first inequality of
\eqref{eq:envelope-bounds} and letting $t\downarrow0$ gives
\[
 \langle\nabla H(a)-\Sigma^{-1}z_a,v\rangle=0
 \qquad\text{for all }v\in\mathbb R^2.
\]
Since $z_a\in M(a)$ is arbitrary,
\[
 M(a)=\{\Sigma\nabla H(a)\}
     =\{a+\Sigma\nabla J(a)\}.
\]

Conversely, suppose that $M(a)=\{Z(a)\}$.
If $a_n\to a$, $z_n\in M(a_n)$ and $z_n\to z$, then
upper semicontinuity of $u$ and continuity of $J$ give
\[
\begin{aligned}
 u(z)-F_{\Sigma,a}(z)
 &\ge\limsup_{n\to\infty}
 \{u(z_n)-F_{\Sigma,a_n}(z_n)\}\\
 &=\lim_{n\to\infty}J(a_n)=J(a).
\end{aligned}
\]
Thus $z=Z(a)$. By local boundedness of the maximizers,
\[
 \lim_{b\to a}\sup_{z_b\in M(b)}|z_b-Z(a)|=0.
\]
It follows from \eqref{eq:envelope-bounds} that
\begin{align*}
 0&\le H(b)-H(a)
 -\langle\Sigma^{-1}Z(a),b-a\rangle\\
 &\le\langle\Sigma^{-1}(z_b-Z(a)),b-a\rangle\\
 &\le\|\Sigma^{-1}\|\,|z_b-Z(a)|\,|b-a|\\
 &=o(|b-a|).
\end{align*}
Hence $H$ is differentiable at $a$ and
\[
 \nabla J(a)
 =\nabla H(a)-\Sigma^{-1}a
 =\Sigma^{-1}(Z(a)-a).
\]
This proves the equivalence and \eqref{eq:uniquecontact}.
Equation~\eqref{eq:Recover_u} follows immediately from
\eqref{eq:Jgeneral}.

Finally, if $\#M(a)=1$ for every $a\in U$, the convergence
of maximizers established above gives $Z\in C(U)$.
By \eqref{eq:uniquecontact}, $J\in C^1(U)$.
The converse follows from the pointwise equivalence.
\end{proof}
The growth assumption can be weakened. The proof only uses
\[
 \frac{h_\Sigma(z)}{|z|}
 =\frac{\frac12\langle z,\Sigma^{-1}z\rangle-u(z)}{|z|}
 \longrightarrow+\infty\qquad (|z|\to\infty),
\]
which ensures the locally uniform compactness of the maximizers.
In particular, logarithmic upper growth may be replaced by the
one-sided subquadratic condition
$\limsup_{|z|\to\infty}u(z)/|z|^2\le0$. 

We now provide additional information about the maximizers in Proposition \ref{prop:DiffAndUniqueMax} under the assumption that $u$ is subharmonic. 

\begin{lemma}[Regularity of the contact region]
\label{lem:open-contact-region}
Let $u$ satisfy the hypotheses of
Proposition~\ref{prop:DiffAndUniqueMax} and assume, in addition,
that $u$ is subharmonic. Fix $\Sigma>0$ and suppose that
\[
 M(a)=\{Z(a)\}\qquad\text{for every }a\in U,
\]
where $U\subset\C$ is open. Then $Z:U\to\Omega:=Z(U)$
is a homeomorphism and $\Omega$ is open.

Moreover, $u\in C^{1,1}_{\loc}(\Omega)$ and
\begin{equation}\label{eq:contact-region-gradient}
 \nabla u(Z(a))
 =\Sigma^{-1}(Z(a)-a)
 =\nabla J(a),\qquad a\in U.
\end{equation}
For every ball $B\Subset\Omega$,
\[
 \Lip(\nabla u|_B)\le\|\Sigma^{-1}\|.
\]
\end{lemma}

\begin{proof}
We set
\[
 v(z)=u(z)-\frac12\langle z,\Sigma^{-1}z\rangle.
\]
By maximality, for every $a\in U$ and $z=Z(a)$, we obtain
\begin{equation}\label{eq:affine-contact-support}
 v(y)-v(z)\le-\langle \Sigma^{-1} a,y-z\rangle,
 \qquad y\in\C.
\end{equation}

Suppose $Z(a)=Z(b)=z$. Then, we have
\[
 v(z+h)-v(z)
 \le\min\{-\langle \Sigma^{-1} a,h\rangle,-\langle \Sigma^{-1} b,h\rangle\}.
\]
Writing $e_\theta=(\cos\theta,\sin\theta)$, the submean
inequality for $u$ gives
\begin{align*}
 -\frac{r^2}{4}\tr \Sigma^{-1}
 &\le\frac1{2\pi}\int_0^{2\pi}
       \big(v(z+re_\theta)-v(z)\big)\dd\theta\\
 &\le-\frac{r}{4\pi}\int_0^{2\pi}
       |\langle \Sigma^{-1}(a-b),e_\theta\rangle|\dd\theta\\
 &=-\frac r\pi|\Sigma^{-1}(a-b)|.
\end{align*}
Dividing by $r$ and letting $r\downarrow0$, we yield
$\Sigma^{-1}(a-b)=0$, hence $a=b$.

By Proposition~\ref{prop:DiffAndUniqueMax}, $Z$ is continuous.
The invariance-of-domain theorem therefore implies that
$\Omega$ is open and $Z:U\to\Omega$ is a homeomorphism.

For $y,z\in\Omega$, applying
\eqref{eq:affine-contact-support} at both points gives
\[
 -\langle AZ^{-1}(y),y-z\rangle
 \le v(y)-v(z)
 \le-\langle AZ^{-1}(z),y-z\rangle.
\]
Since $Z^{-1}$ is continuous,
\[
 v(y)-v(z)
 =-\langle AZ^{-1}(z),y-z\rangle+o(|y-z|).
\]
Consequently, $v\in C^1(\Omega)$ and
\[
 \nabla u(z)=Az+\nabla v(z)
            =A(z-Z^{-1}(z)).
\]
Taking $z=Z(a)$ and using \eqref{eq:uniquecontact}
proves \eqref{eq:contact-region-gradient}.

Finally, \eqref{eq:affine-contact-support} implies that $v$
is concave on every ball contained in $\Omega$.
Fix a ball $B\Subset\Omega$ and let
$u_\epsilon=u*\rho_\epsilon$ be a standard mollification.
By concavity of $v$ and subharmonicity of $u$,
\[
 D^2u_\epsilon\le A,
 \qquad
 \tr(D^2u_\epsilon)\ge0
 \quad\text{on }B
\]
for all sufficiently small $\epsilon>0$.
If $\lambda_1\le\lambda_2$ are the eigenvalues of
$D^2u_\epsilon$, then
\[
 -\|A\|\le-\lambda_2\le\lambda_1
 \le\lambda_2\le\|A\|.
\]
Thus, for every $y,z\in B$,
\[
 |\nabla u_\epsilon(y)-\nabla u_\epsilon(z)|
 \le\|A\|\,|y-z|.
\]
Letting $\epsilon\downarrow0$ yields
\[
 \Lip(\nabla u|_B)\le\|A\|=\|\Sigma^{-1}\|,
\]
and hence $u\in C^{1,1}_{\loc}(\Omega)$.
\end{proof}

We now turn to the proof of local transport result in Theorem \ref{thm:local-contacts}. 
\begin{proof}
Our key tool is \eqref{eq:DoubleEquals}, which states that the same function $J_{\Sigma_0}$ can be computed as two different suprema. By Proposition \ref{prop:DiffAndUniqueMax}, the assumed uniqueness of maximizers for the function $S_0-F_{\Sigma_0,a}$ guarantees differentiability of the function $J_{\Sigma_0}(a)$, for $a\in U$. Once differentiability of $J_{\Sigma_0}$ is established, we can apply Proposition \ref{prop:DiffAndUniqueMax} in the reverse direction to the second equality in \ref{eq:DoubleEquals}, giving unique maximizers for the function $u_t-F_{\Sigma_t,a}$, for $a\in U$. 

The unique maximizers, which we denote as $z_0(a)$ and $z_t(a)$, respectively, can be read off from \eqref{eq:uniquecontact} as 
\[
z_0(a)=a+\Sigma_0\nabla J(a);\quad z_t(a)=a+\Sigma_t\nabla J(a),
\]
so that

\begin{align*}
z_t(a)&=z_0(a)+(\Sigma_t-\Sigma_0)\nabla J(a)\\
&=z_0(a)+D_t\nabla J(a).
\end{align*}
Finally, we use \eqref{eq:contact-region-gradient} in Lemma \ref{lem:open-contact-region}, to get 
\begin{align*}
z_t(a)&=z_0(a)+D_t\nabla S_0(z_0(a))\\
&=z_0(a)+t m_0(z_0(a)),
\end{align*}
where the second equality comes from the form \eqref{eq:Dmatrix} of the matrix $D_t$. 

If we then apply \eqref{eq:contact-region-gradient} to both equalities in \eqref{eq:DoubleEquals}, we find that $\nabla S_0(z_0(a))=\nabla u_t (z_t(a))$, from which \eqref{eq:local-cauchy-contact} follows. Meanwhile, we may compute the function $J_{\Sigma_0}(a)$ using the maximizers for the two suprema in \eqref{eq:DoubleEquals}. If we use the notation $p=\nabla S_0(z_0(a))$, we obtain
\begin{align*}
 u_t(z_t(a))-S_0(z_0(a))
 &=F_{\Sigma_t,a}(z_t(a))-F_{\Sigma_0,a}(z_0(a))\\
 &=\tfrac12\langle  p,(\Sigma_t-\Sigma_0)p\rangle\\
 &=\tfrac12\langle  p,D_t p\rangle\\
 &=\operatorname{Re}\!\big(t m_0(z_0(a))^2\big).
\end{align*}

Finally apply Lemma~\ref{lem:open-contact-region} to $u_t$ and
$\Sigma_t$. It makes $\Omega_t$ open and gives the local regularity of
$u_t$. 
\end{proof}
\subsection{Limits for monic polynomials}\label{ss:monic}

We now determine when the monic polynomials $P_N$ and $Q_{N,t}$ have the same limiting potentials as $\widehat P_N$ and $\widehat Q_{N,t}$ in \eqref{eq:normalization}.

\begin{proposition}\label{thm:potentials}
Let $P_N$ be monic polynomials of degree $N$. Assume only that $\nu_{P_N}\weakto\mu_0$ with $\mu_0$ compactly supported, and use \eqref{eq:normalization}. The following conditions are equivalent:
\begin{enumerate}
\item \label{cond:log-tails} The logarithmic tails satisfy
\begin{equation}\label{eq:LUI}
 \lim_{M\to\infty}\limsup_{N\to\infty}
 \int_{|w|>M}\log(1+|w|)\dd\nu_{P_N}(w)=0.
\end{equation}
\item\label{cond:normalization}  $N^{-1}\log A_N\to0$ as $N\to \infty$.
\item \label{cond:monic-potentials} $N^{-1}\log|P_N|^2\to S_0$ in $L^1(E)$ for one (equivalently, every) bounded measurable set $E\subset\C$ of positive area.
\end{enumerate}
If ~\textup{(\ref*{cond:monic-potentials})} holds for one such set $E$, it holds for every such set. When these conditions hold, $\widehat Q_{N,t}$ may be replaced by $Q_{N,t}$ in every normalized potential convergence established in this paper. 
\end{proposition}
\begin{proof}
$\eqref{cond:log-tails}\Leftrightarrow \eqref{cond:normalization}$: By \eqref{eq:normalization} and the definition of the empirical root measure,
\[
 c_N:=\frac1N\log A_N
 =\int_{|w|>R}\log(1+|w|)\dd\nu_{P_N}(w)\ge0.
\]
Since $\supp\mu_0\subset B(0,R)$, by applying the Portmanteau theorem to the
closed set $\{|w|\ge R\}$, we have
\[
 \limsup_{N\to\infty}\nu_{P_N}(\{|w|\ge R\})
 \le \mu_0(\{|w|\ge R\})=0.
\]
Therefore, for each fixed $M>R$, we have
\begin{equation*}
 0\le c_N-\int\limits_{|w|>M}\log(1+|w|)\dd\nu_{P_N}(w)
 \le \log(1+M)\,\nu_{P_N}(\{|w|\ge R\})\longrightarrow 0.
\end{equation*}
Thus for each $M>R$ the inner limit superior in \eqref{eq:LUI}
equals $\limsup_{N\to\infty}c_N$. The outer limit has the same value.
Since $c_N\ge0$, the logarithmic tail condition holds if and only if $c_N\to0$.\\

$\eqref{cond:normalization}\Leftrightarrow \eqref{cond:monic-potentials}$: Let $E$ be a bounded measurable set with its positive area $|E|$. By
Lemma~\ref{lem:projective}, we have
$N^{-1}\log|\widehat P_N|^2\to S_0$ in $L^1(E)$ as $N\to \infty$.
Since $P_N=A_N\widehat P_N$, we have almost everywhere
\[
 \frac1N\log|P_N|^2-S_0
 =\left(\frac1N\log|\widehat P_N|^2-S_0\right)+2c_N.
\]
The reverse triangle inequality in $L^1(E)$ gives
\[
 \left|\left\|\frac1N\log|P_N|^2-S_0\right\|_{L^1(E)}
        -2c_N|E|\right|
 \le \left\|\frac1N\log|\widehat P_N|^2-S_0\right\|_{L^1(E)}
 \longrightarrow0.
\]
If \eqref{cond:normalization} holds, then $\lim\limits_{N\to\infty}c_N= 0$,
so the monic potentials converge to $S_0$ in $L^1(E)$ for every such $E$.
Conversely, if \eqref{cond:monic-potentials} holds for some $E$,
then $2c_N|E|\to 0$. Since $|E|>0$, we obtain $c_N\to 0$ as $N\to \infty$, which is
\eqref{cond:normalization}.
More generally, convergence to $S_0+C$ in $L^1(E)$ is equivalent to
$2c_N\to C$, since $\|2c_N-C\|_{L^1(E)}=|2c_N-C|\,|E|$.\\

\smallskip
The same $A_N$ is used at every time. Thus for each $t\in\C$,
\[
 \frac1N\log|Q_{N,t}|^2
 =\frac1N\log|\widehat Q_{N,t}|^2+2c_N
 \quad\text{a.e.}.
\]
On any bounded disk $B$
its $L^1$ norm is $2c_N|B|$ and its $W^{1,p}$ norm is
$2c_N|B|^{1/p}$ for $1\le p<2$. Both tend to zero under \eqref{cond:normalization} independently of $t$.
For $N^{-1}\log|Q_{N,t}|$ the shift is $c_N$. This completes the proof.
\end{proof}

\section{Global compactness without initial regularity}
\label{sec:noregularity}

In this section, we describe the results we can obtain under the minimal assumption that $\nu_{P_N}$ converges weakly to a compactly supported probability measure $\mu_0$. We do not assume here that the Cauchy transform of $\mu_0$ is Lipschitz and even if it is Lipschitz with constant $L$, we do not assume that $\vert t\vert<1/L$. Our method uniquely determines the log potential and Cauchy transform near infinity for any subsequential limit of the empirical root measures $\nu_{Q_{N,t}}$.

Equation \eqref{eq:exteriorCauchy} uniquely identifies the Cauchy transform near infinity for every subsequential limiting measure $\mu_t$. The Cauchy transform near infinity, meanwhile, determines the holomorphic moments of $\mu_t$, that is, the quantities
\[
\int_{\mathbb C}z^k\dd \mu_t(z),\quad k=0,1,2,\ldots,
\]
since these moments are the coefficients of the Laurent expansion at infinity of the Cauchy transform. These holomorphic moments, however, do not uniquely determine $\mu_t$. 

In general, the holomorphic moments of the empirical root measures $\nu_{Q_{N,t}}$ need not converge to the holomorphic moments of $\mu_t$, even at $t=0$, because a single very large root can destroy the convergence. On the other hand, if the holomorphic moments of $\nu_{P_N}$ converge to the holomorphic moments of $\mu_0$ (for example, if the roots of $P_N$ are bounded uniformly in $N$), then \cite[Theorem 5.1]{HallHo2025} shows that the moments of $\nu_{Q_{N,t}}$ converge to the moments of $\mu_t$ (as determined by \eqref{eq:exteriorCauchy}). 

We now provide the proof of Theorem \ref{thm:globalcompact}.

\begin{proof}[Proof of Theorem~\ref{thm:globalcompact}]
Let $t_N\to t$ in $\C$. The case $t_N\equiv t$ gives the
fixed-time assertion.

\smallskip
Fix $v>|t|$ and set $\Sigma_s=\frac v2 I+D_s$.
By \eqref{eq:Dmatrix}, the eigenvalues of $\Sigma_{t_N}$ are
$(v\pm|t_N|)/2$. Thus $\lim\limits_{N\to\infty}\Sigma_{t_N}=\Sigma_t>0$. For fixed $a\in\mathbb{C}$ and all large $N$, we put
\begin{equation*}
 G_N=u_{N,t_N}-F_{\Sigma_{t_N},a}.
\end{equation*}
By \eqref{eq:transfer} and \eqref{eq:Jv}, we have
\[
\lim_{N\to\infty}\frac1N\log\int_\C e^{NG_N}\dd A
 =J_v(a):=\sup_{w\in\C}
 \left\{S_0(w)-\frac{|w-a|^2}{v}\right\}\in\R,
\]
since the logarithm of the Gaussian prefactor is $o(N)$.
By \eqref{eq:globalbound},
$G_N(z)\le C_a-c|z|^2$ for a constant $c>0$ independent of $N$.
Hence, we have
\begin{equation*}
 \int\limits_{\mathbb{C}} e^{NG_N}\dd A
 \le e^{(N-1)\sup\limits_{\mathbb{C}} G_N}
 \int\limits_{\mathbb{C}} e^{C_a-c|z|^2}\dd A.
\end{equation*}
If $u_{N,t_N}\to-\infty$ locally uniformly along a subsequence,
the quadratic bound would give $\sup\limits_\C G_N\to-\infty$,
contradicting with $J_v(a)>-\infty$.

Since $t_N\to t$, the bound \eqref{eq:globalbound} gives
\[
 u_{N,t_N}(z)\le C+2\log(1+|z|)=:g(z),
\]
where $C$ is independent of $N$.
By the compactness theorem for subharmonic functions,
every subsequence admits a further subsequence which
either converges locally uniformly to $-\infty$ or
converges in $L^1_{\loc}(\C)$ to a subharmonic function
$u\not\equiv-\infty$.
The preceding argument excludes the first alternative.
Passing to a subsequence, we may therefore assume that
\[
 u_{N,t_N}\longrightarrow u
 \qquad\text{in }L^1_{\loc}(\C).
\]

For every $z\in\C$ and $r>0$,
\[
 \frac1{\pi r^2}\int_{B(z,r)}u\dd A
 =\lim_{N\to\infty}
 \frac1{\pi r^2}\int_{B(z,r)}u_{N,t_N}\dd A
 \le\frac1{\pi r^2}\int_{B(z,r)}g\dd A.
\]
Letting $r\downarrow0$ and using subharmonicity of $u$
and continuity of $g$, we obtain
\[
 u(z)\le C+2\log(1+|z|).
\]

Now fix any $a\in\C$ and $v>|t|$.
Since $\Sigma_{t_N}\to\Sigma_t>0$, we have
\[
 F_{\Sigma_{t_N},a}\longrightarrow F_{\Sigma_t,a}
 \qquad\text{locally uniformly on }\C.
\]
Moreover, for all sufficiently large $N$,
\[
 F_{\Sigma_{t_N},a}(z)
 \ge\frac{|z-a|^2}{v+|t_N|}
 \ge\frac{|z-a|^2}{2v}.
\]
Hence Lemma~\ref{lem:laplace} gives
\begin{align*}
 &\lim_{N\to\infty}\frac1N
 \log\int_\C
 e^{N(u_{N,t_N}(z)-F_{\Sigma_{t_N},a}(z))}\dd A(z)\\
 &\qquad=\sup_{z\in\C}
 \{u(z)-F_{\Sigma_t,a}(z)\}.
\end{align*}
On the other hand, by \eqref{eq:transfer} and
\eqref{eq:Jv}, the same limit equals $J_v(a)$.
Consequently,
\begin{equation}\label{eq:general-envelope}
 \sup_{w\in\C}\{S_0(w)-F_{\Sigma_0,a}(w)\}
 =J_v(a)
 =\sup_{z\in\C}\{u(z)-F_{\Sigma_t,a}(z)\}.
\end{equation}
Since the convergent subsequence was independent
of $a$ and $v$, \eqref{eq:general-envelope} holds for
all $a\in\mathbb{C}$ and $v>|t|$. We write $K=\supp\mu_0$ and
$d(w)=\operatorname{dist}(w,K)$.
For $d(w)>\sqrt v$, we set
\begin{equation*}
     a_v(w)=w-v\overline{m_0(w)}.
\end{equation*}

Integrating $\log x\le x-1$ with
$x=|y-\lambda|^2/|w-\lambda|^2$ against $\mu_0$, we get
\begin{equation*}
 S_0(y)-S_0(w)
 \le 2\operatorname{Re}\big((y-w)m_0(w)\big)
       +\frac{|y-w|^2}{d(w)^2}.
\end{equation*}
Consequently, for  $a=a_v(w)$, we have
\begin{equation*}
 S_0(y)-\frac{|y-a|^2}{v}
 \le S_0(w)-\frac{|w-a|^2}{v}
 -\left(\frac{1}{v}-\frac{1}{d(w)^2}\right)|y-w|^2.
\end{equation*}
Thus, we have $w$ is the unique global maximizer at $a_v(w)$.
Since
\begin{equation*}
 \det Da_v(w)
 =1-v^2|m_0'(w)|^2
 \ge 1-\frac{v^2}{d(w)^4}>0,
\end{equation*}
the set $U_v=a_v(\{w:d(w)>\sqrt v\})$ is open.

Fix $a\in U_v$ and we write $a=a_v(w)$.
By Proposition~\ref{prop:DiffAndUniqueMax} applied to
the first supremum in \eqref{eq:general-envelope},
$J_v\in C^1(U_v)$ and
\[
 p:=\nabla J_v(a)
 =\Sigma_0^{-1}(w-a)
 =\frac2v(w-a)
 =2\overline{m_0(w)},
\]
where we identify $\R^2$ with $\C$.

Since the second supremum defines the same differentiable
function $J_v$, the converse implication in the proposition
gives a unique maximizer $z$ of $u-F_{\Sigma_t,a}$.
By \eqref{eq:uniquecontact} and \eqref{eq:Dmatrix},
\begin{align*}
 z&=a+\Sigma_t p\\
  &=w+D_t p\\
  &=w+\frac t2\overline p\\
  &=w+tm_0(w)\\
  &=T_t(w).
\end{align*}
Uniqueness holds for every $a\in U_v$, so
Lemma~\ref{lem:open-contact-region} applied to $u$ gives
\[
 \nabla u(z)=p,\qquad
 (\partial_z u)(T_t(w))
 =\tfrac12\overline p=m_0(w).
\]
Evaluating the two suprema in \eqref{eq:general-envelope}
at their maximizers yields
\begin{align*}
 u(T_t(w))-S_0(w)
 &=F_{\Sigma_t,a}(z)-F_{\Sigma_0,a}(w)\\
 &=\tfrac12\langle p,(\Sigma_t-\Sigma_0)p\rangle\\
 &=\tfrac12\langle p,D_t p\rangle\\
 &=\operatorname{Re}\big(t m_0(w)^2\big).
\end{align*}

For each $w$ such that $d(w)>\sqrt{|t|}$, we can choose
\begin{equation*}
 |t|<v<d(w)^2.
\end{equation*}
Thus both identities hold throughout this region.

Suppose $d(z)>2\sqrt{|t|}$ and put $\rho=d(z)/2$.
For $w\in\overline B(z,\rho)$, we have $d(w)\ge\rho$
and
\begin{equation*}
 |tm_0(w)|\le\frac{|t|}{\rho}<\rho,\qquad
 |tm_0'(w)|\le\frac{|t|}{\rho^2}<1.
\end{equation*}
Thus, we have $w\mapsto z-tm_0(w)$ is a contraction of this disk
into its interior. Its fixed point $W_t(z)$ satisfies
\begin{equation*}
 1+tm_0'(W_t(z))\ne 0.
\end{equation*}
The implicit function theorem gives a local holomorphic
inverse, which stays inside the corresponding disks for
nearby $z$ and hence agrees with $W_t$ by uniqueness.
Moreover,
\begin{equation*}
 |W_t(z)-z|\le\frac{|t|}{\rho}=O(|z|^{-1})
 \qquad (|z|\to\infty).
\end{equation*}

Since $d(W_t(z))\ge\rho>\sqrt{|t|}$, from the contact identities
we have
\begin{align*}
 u(z)&=S_0(W_t(z))
 +\operatorname{Re}\big(t m_0(W_t(z))^2\big),\\
 \partial_z u(z)&=m_0(W_t(z)).
\end{align*}
The right sides are independent of the subsequence.
Since $m_0\circ W_t$ is holomorphic, $u$ is harmonic on
$\{d>2\sqrt{|t|}\}$. By compact support of $\mu_0$,
\begin{equation*}
 u(z)=2\log|z|+o(1)\qquad (|z|\to\infty).
\end{equation*}

Let $\nu=(4\pi)^{-1}\Delta u$ and
$R=\max_{\lambda\in K}|\lambda|$.
Then $\nu\ge 0$ and
\begin{equation*}
\supp\nu\subseteq\{z:d(z)\le2\sqrt{|t|}\}
 \subseteq E_t:=\{z:|z|\le R+2\sqrt{|t|}\}.
\end{equation*}
We set
\begin{equation*}
 S_\nu(z)=\int_\C\log|z-\lambda|^2\dd\nu(\lambda).
\end{equation*}
Since $\Delta(u-S_\nu)=0$ in distributions, Weyl's lemma
gives $u-S_\nu=h$ almost everywhere for an entire harmonic
function $h$. By compact support of $\nu$,
\[
 h(z)=2(1-\nu(\C))\log|z|+o(1)
 \qquad (|z|\to\infty).
\]
Averaging over $|z|=r$ gives
\[
 h(0)=2(1-\nu(\C))\log r+o(1)
 \qquad (r\to\infty).
\]
Thus $\nu(\C)=1$, so $h$ tends to zero at infinity and
vanishes identically. Taking disk averages gives
$u=S_\nu$ everywhere.

Finally, along the chosen subsequence,
\[
 \nu_{Q_{N,t_N}}
 =\frac1{4\pi}\Delta u_{N,t_N}
 \longrightarrow\frac1{4\pi}\Delta u
 =\nu
\]
in distributions, hence vaguely. Since $\nu(\C)=1$,
the convergence is weak.
\end{proof}
 
\section{Explicit deterministic limit for $\vert t\vert <1/L$ }\label{sec:smallt}
In this section, we analyze the heat flow applied to a sequence of polynomials $P_N$ with limiting root distribution $\mu_0$ whose Cauchy transform $m_0$ is Lipschitz with constant $L$. For $t$ with $\vert t\vert<1/L$, we compute the limiting root distribution of the heat-evolved polynomials as the push-forward of $\mu_0$ under the transport map in Definition \ref{def:transportAndDisk}. We also obtain the additional properties listed in Theorem \ref{thm:main}. The proof is by showing that the conditions of the local result in Theorem \ref{thm:local-contacts} actually hold globally.

Throughout the section, we always assume that $m_0$ is Lipschitz with constant $L$ and that $\vert t\vert<1/L$. 

\subsection{Unique initial maximizers}
In this subsection show that we can obtain unique maximizers in Theorem \ref{thm:local-contacts} globally, that is for all $a\in\mathbb C$, provided that $\vert t\vert<1/L$. 

\begin{lemma}[Initial regularity]\label{lem:regularity}
Suppose that $\mu_0$ is a compactly supported probability measure on $\C$
and $\Lip(m_0)\le L$. Then, one has
\begin{equation}\label{mu_0_den}
     \mu_0=\rho_0\, dA,\qquad
 0\le\rho_0\le\frac{L}{\pi}\quad\text{a.e.}
\end{equation}

Moreover, $S_0\in C^1(\mathbb{C})$ with globally Lipschitz gradient and
\begin{equation}\label{eq:gradient}
 \nabla S_0=2(\operatorname{Re}m_0,-\operatorname{Im}m_0),
 \qquad
 \Lip(\nabla S_0)=2\Lip(m_0)\le 2L,
\end{equation}
where $m_0$ is bounded and, as $|z|\to\infty$,
\begin{equation}\label{eq:infinity}
 m_0(z)=\frac1z+O(|z|^{-2}),\qquad
 S_0(z)=2\log|z|+O(|z|^{-1}).
\end{equation}
\end{lemma}

\begin{proof}
First, we observe that
\begin{equation*}
 |\partial_{\bar z}m_0|
 \le \frac{1}{2}\big(
 |\partial_x m_0|+|\partial_y m_0|\big)
 \le L\quad\text{a.e.}
\end{equation*}
Since $\partial_{\bar z}m_0=\pi\mu_0$ in distributions
and $\mu_0\ge0$, \eqref{mu_0_den} follows.

As $\rho_0$ is bounded and compactly supported, by continuity of
translations of $\log|\cdot|^2$ in $L^1_{\loc}(\mathbb{C})$ we imply
$S_0\in C(\mathbb{C})$. The distributional identity
\begin{equation*}
     \partial_x S_0-i\partial_y S_0=2\partial_z S_0=2m_0
\end{equation*}
shows that both weak derivatives are continuous. Hence, we have
$S_0\in C^1(\mathbb{C})$ and \eqref{eq:gradient} follows.

Finally, uniformly for $w\in\supp\mu_0$ as $|z|\to\infty$,
\begin{align*}
 \frac{1}{z-w}-\frac{1}{z}
 &=\frac{w}{z(z-w)}=O(|z|^{-2}),\\
 \log|z-w|^2-2\log|z|
 &=\log|1-w/z|^2=O(|z|^{-1}).
\end{align*}
Integration against $\mu_0$ gives \eqref{eq:infinity}.
Thus $m_0$ is bounded by continuity and decay at infinity.
\end{proof}
We assume that $m_0$ is Lipschitz with $L$ is a constant and that $\vert t\vert <1/L$. Then we choose $v$ with
\begin{equation}\label{eq:vCondition}
\vert t\vert <v<1/L 
\end{equation}
and take 
\begin{equation}\label{eq:Sigma0formula}
\Sigma_0=(v/2)I.
\end{equation}
Then it is easy to check that the matrix
\[
\Sigma_t=\Sigma_0+D_t=\frac v2I+D_t,
\]
where $D_t$ is as in \eqref{eq:Dmatrix}, is still positive.  
\begin{proposition}\label{prop:global-maximizers}
Assume that $m_0$ is Lipschitz with constant $L$ and that $\vert t\vert<1/L$. Then the transport map $T_t$ is a bi-Lipschitz homeomorphism. Furthermore, if  $v$ and $\Sigma_0$ are as in \eqref{eq:vCondition} and \eqref{eq:Sigma0formula}, then for each $a\in \mathbb C$, the function
\[
 w\longmapsto S_0(w)-F_{\Sigma_0,a}(w)
\]
has a unique maximizer $z_0(a)$.
\end{proposition}
It follows that Theorem \ref{thm:local-contacts} actually holds globally in this setting. 
\begin{proof}
A $C^1$ function $f$ is strongly convex with modulus $c$ if it lies above its tangent line by a quadratic amount:
\[
f(y)\ge f(x)+\nabla f(x)\cdot(y-x)+\frac c2\vert y-x\vert^2.
\]
If $f$ is $C^2$, a sufficient condition for strong convexity is that the Hessian of $f$ is everywhere bounded below by $cI$. 

We then claim that the function $f:=F_{\Sigma,a}-S_0$ is strongly convex with modulus $2(1/v-L)$. If $S_0$ is $C^2$, we can use the Lipschitz condition on $m_0=\partial_z S_0$ to bound the Hessian of $f$. In general,  note that the function $F_{\Sigma,a}$ has Hessian $\Sigma^{-1}=\frac 2v I$ and is therefore strongly convex with modulus $2/v$. Then, writing $S_0(w)-S_0(z)$ as the integral of $\nabla S_0$ over the connecting segment and using \eqref{eq:gradient}, we can show that
\begin{align*}
S_0(w)\le S_0(z)+\nabla S_0(z)\cdot(w-z)+L\vert w-z\vert^2.
\end{align*}
Using the strong convexity of $F_{\Sigma,a}$ and the above inequality, we get
\[
f(w)\ge f(z) +\nabla f(z)\cdot (w-z)+(1/v-L)\vert w-z\vert^2,
\]
which gives the claimed modulus.

The objective function in \eqref{eq:Jv} is then concave and tends to $-\infty$ at infinity, guaranteeing that there is a unique maximizer for each $a$.  Its critical-point equation is
\begin{equation}\label{z0FromA}
 z_0(a)=a+\Sigma\nabla S_0(z_0(a)).
\end{equation}

For each fixed $a$, the map $w\mapsto a+\Sigma\nabla S_0(w)$ is a contraction of $\mathbb{R}$ with constant $k=vL<1$. From the contraction mapping, we conclude that there exists $z_0(a)$ for all $a$.  To record the dependence on the
center, set $A(w)=w-\Sigma\nabla S_0(w)$. Since $\|\Sigma\|\Lip(\nabla S_0)\le vL=k$, the triangle inequality gives
\begin{equation}\label{eq:center-bilip}
 (1-k)|w-w'|\le |A(w)-A(w')|\le(1+k)|w-w'|.
\end{equation}
From the fixed-point argument, we have $A$ is onto, while the left inequality makes it one-to-one. Thus, we have $A$ and $a\mapsto z_0(a)$
are inverse bi-Lipschitz homeomorphisms.  More explicitly, we have
\begin{equation}\label{eq:maximizer-bilip}
 \frac{|a-b|}{1+vL}\le |z_0(a)-z_0(b)|
 \le\frac{|a-b|}{1-vL}.
\end{equation}
Now, we will show the differentiability of $J$ by a direct envelope argument. We write  $z=z_0(a)$, $z_h=z_0(a+h)$, and
$p=\Sigma^{-1}(z-a)$. Comparing the two suprema with $z$ and $z_h$ respectively, we have
\begin{equation}\label{japlush}
 -\frac12\langle h,\Sigma^{-1}h\rangle
 \le J(a+h)-J(a)-\langle p,h\rangle
 \le \langle\Sigma^{-1}(z_h-z),h\rangle
       -\frac12\langle h,\Sigma^{-1}h\rangle.
\end{equation}
By \eqref{eq:maximizer-bilip}, both bounds are $O(|h|^2)$.
Consequently, we have
\begin{equation*}
     \nabla J(a)=\Sigma^{-1}(z_0(a)-a)
            =\nabla S_0(z_0(a)).
\end{equation*}
The latter expression and \eqref{eq:maximizer-bilip} yield
\begin{equation}\label{eq:J-gradient-lipschitz}
 |\nabla J(a)-\nabla J(b)|
 \le \frac{2L}{1-vL}|a-b|,
\end{equation}
so $J\in C^{1,1}(\R^2)$. Notice also that the two-sided comparison
\eqref{japlush} requires only $z_0(a+h)\to z_0(a)$ to prove
differentiability; a Lipschitz estimate is needed here for the
stronger $C^{1,1}$ conclusion.

\end{proof}

\subsection{Push-forward theorem, Hamilton--Jacobi equation, and uniform convergence}\label{ss:pushforward}

In the previous section, we showed that Theorem \ref{thm:local-contacts} actually holds globally when $m_0$ is Lipschitz with constant $L$ and $\vert t\vert<1/L$. Thus, the function $u_t$ in the Theorem \ref{thm:local-contacts} is actually globally determined by the formula \eqref{eq:local-action-contact}, which relates $u_t$ to the log potential $S_0$ of $\mu_0$. 

\begin{lemma}
    If $m_0$ is Lipschitz with constant $L$ and $\vert t\vert<1/L$, then the empirical root measures $\nu_{Q_{N,t}}$  converge weakly to a probability measure $\mu_t$ and its log potential is the function $u_t$ uniquely determined by \eqref{eq:local-action-contact}.
\end{lemma}
\begin{proof}
Since the subsequential limit $u_t$ of the functions $u_{N,t}$ is independent of the choice of subsequence ($u_t$ is uniquely determined everywhere by \eqref{eq:local-action-contact}), the full sequence $u_{N,t}$ actually converges to $u_t$ in $L^1{\operatorname{loc}}$. In that case, we may apply Theorem \ref{thm:globalcompact} to the full sequence and conclude that $\nu_{Q_{N,t}}$ converges weakly to a probability measure $\mu_t$ whose log potential is $u_t$. 
\end{proof}
 
We now derive some additional properties of $\mu_t$ and its log potential. Now that $u_t$ is known to be log potential of $\mu_t$, we use the notation
\[
S_t=u_t.
\]
\medskip

\textbf{The push-forward theorem.} We now obtain the push-forward result \eqref{eq:weak-main} in Theorem \ref{thm:main}. Our strategy is to compute the density of $\mu_t$ from the formula \eqref{eq:local-cauchy-contact} for its Cauchy transform and compare it to the density of the pushed-forward measure $(T_t)_\#\mu_0$. Note that \eqref{eq:local-action-contact} actually holds globally under our current assumptions.

\begin{proof}[Proof of the push-forward result]
The continuous family $s\mapsto T_{st}$ consists of bi-Lipschitz homeomorphisms for $0\le s\le1$, so $T_t$ preserves orientation. By Rademacher's theorem, $m_0$ is differentiable almost everywhere; we use the notation
\begin{equation}\label{eq:ab}
 a_0(w)=\partial_wm_0(w),\qquad
 b_0(w)=\partial_{\bar w}m_0(w)=\pi\rho_0(w)
\end{equation}
at their almost-everywhere points of definition. The real-variables Jacobian of $T_t$ can then be computed as
\begin{equation}\label{eq:jacobian}
 j_t(w)=|1+t a_0(w)|^2-|t b_0(w)|^2,
\end{equation}
with
\begin{equation}\label{eq:jtInequality}
j_t(w)\ge(1-|t|L)^2>0\quad\text{a.e.},
\end{equation}
by \eqref{eq:bilip} and orientation preservation.

Now, by \eqref{eq:local-cauchy-contact}, the Cauchy transform $m_t$ of $\mu_t$ can be computed (for $\vert t \vert<1/L$) as
\[
m_t(z)=m_0(T_t^{-1}(z)).
\]
Then $m_t$ is Lipschitz because $m_0$ is Lipschitz and $T_t$ is bi-Lipschitz. Thus, $\mu_t$ is absolutely continuous with density $\rho_t$ given by
\begin{equation}\label{rhotFormula}
\rho_t(z)=\frac{1}{\pi}\partial_{\bar z}m_0(T_t^{-1}(z)).
\end{equation}

We then compute the derivative on the right-hand side of \eqref{rhotFormula} using the Lipschitz chain rule \cite[Theorem 4.4]{EvansGariepy2015} and the inverse function theorem. Using the notation $w=T_t^{-1}(z)$, the inverse Wirtinger matrix is
\[
 \begin{pmatrix}w_z&w_{\bar z}\\\bar w_z&\bar w_{\bar z}\end{pmatrix}
 =\frac1{j_t(w)}
 \begin{pmatrix}
  \overline{1+t a_0(w)}&-t b_0(w)\\
  -\overline{t b_0(w)}&1+t a_0(w)
 \end{pmatrix}.
\]
Then by the chain rule and \eqref{rhotFormula}, we have, for almost every $z$, 
\begin{align*}
    \rho_t(z)&=\frac{1}{\pi}\left(\frac{\partial m_0}{\partial w}\frac{\partial w}{\partial\bar z}+\frac{\partial m_0}{\partial \bar w}\frac{\partial\bar w}{\partial\bar z}\right)\\
    &=\frac 1\pi\frac{-t a_0(w)b_0(w)+b_0(w)(1+t a_0(w))}{j_t(w)}\\
    &=\frac 1\pi\frac{b_0(w)}{j_t(w)}\\
    &=\frac{\rho_0( w)}{j_t(w)}.
\end{align*}

On the other hand, the change-of-variables theorem for bi-Lipschitz maps \cite[Theorem 3.9]{EvansGariepy2015} tells us that the density of the pushed-forward measure $(T_t)_\#\mu_0$ at $z$ is \emph{also} given (almost everywhere) by $\rho_0(w)/j_t(w)$. 
\end{proof}

As a consequence of \eqref{eq:jtInequality}, we obtain the following bound on the density $\rho_t$ of $\mu_t$:
\begin{equation}\label{eq:densitybound}
 \|\rho_t\|_\infty\le\frac{\|\rho_0\|_\infty}{(1-|t|L)^2}\le \frac 1\pi\frac{L}{(1-|t| L)^2}.
\end{equation}

\medskip

\textbf{The Hamilton--Jacobi equation.} 
We now derive the Hamilton--Jacobi equation \eqref{eq:HJ-main} for the log potential $S_t$ of the limiting root measure $\mu_t$ of the heat-evolved polynomials $Q_{N,t}$. To motivate this result, we quote an elementary result from \cite{HallHo2025}. Normalize $P_N$ to be monic, so that $Q_{N,t}$ is also monic for all $t$. Then 
\[
S^N_t(z):=\frac 1N\log\left(\vert Q_{N,t}\vert^2\right)
\]
is the log potential of the empirical root measure of $Q_{N,t}$. A simple calculation \cite[Proposition 4.1]{HallHo2025} shows that for each fixed $N$, the function $S^N_t$ satisfies the PDE
\begin{equation}\label{finiteN_PDE}
\partial_t S^N_t(z)=-\frac 12\left(\partial_zS^N_t\right)^2-\frac{1}{2N}\partial_z^2S^N_t,
\end{equation}
away from the roots of $Q_{N,t}$, where we have adapted the result in \cite{HallHo2025} to our current sign convention. (Here $\partial_t$ and $\partial_z$ are Wirtinger derivatives [or Cauchy--Riemann operators] in the complex variables $t$ and $z$.) The formal large-$N$ limit of \eqref{finiteN_PDE} is the desired PDE in \eqref{eq:HJ-main}. We emphasize, however, that our proof of \eqref{eq:HJ-main} is not based on this sort of limiting argument. 

We also note that we can obtain more conventional real-variables PDEs for $S_t$ as follows. Let $t=t_1+it_2$ with $t_1,t_2\in\mathbb R$. Then by taking the real and imaginary parts of \eqref{eq:HJ-main}, we obtain
\[
 \partial_{t_1}S_t=-\frac 14\left((\partial_xS_t)^2-(\partial_y S_t)^2\right),\qquad
 \partial_{t_2}S_t=-\frac 12(\partial_xS_t)(\partial_y S_t).
\]
\begin{proof}[Proof of the PDE for $S_t$]
The proof proceeds by differentiating the ``action formula'' \eqref{eq:action-main} for the function $u_t$, which we now call $S_t$. For $t$ in a compact set inside the disk $D_L=\{t:\vert t \vert<1/L\}$, we claim that the inverse function $w=T_t^{-1}(z)$ is jointly Lipschitz in $(t,z)$. To see this, we consider $T_{t_1}^{-1}(z_1)$ and $T_{t_2}^{-1}(z_2)$ and apply the bi-Lipschitz map $T_{t_1}$ to each quantity, which decreases the distance between them by at most a constant factor. Since $T_1(w)=T_2(w)+(t_1-t_2)m_0(w)$, we find that
\[
T_{t_1}(T_{t_1}^{-1}(z_1))=z_1;\quad T_{t_1}(T_{t_2}^{-1}(z_2))=z_2+(t_1-t_2)m_0(T_{t_2}^{-1}(z_2)).
\]
Since $m_0$ is bounded, the distance between these two quantities is bounded by a constant times $\vert z_1-z_2\vert+\vert t_1 -t_2\vert$. 

We now make the change of variables $(t,w)\mapsto(t,z)$, where $z=T_t(w)$. This change of variables and its inverse are locally bi-Lipschitz, so they preserve null sets. We can then see that the right-hand side of \eqref{eq:action-main} is locally Lipschitz in these variables, and the Lipschitz version of the chain rule is valid at almost every point. 

We now take the Wirtinger derivative of both sides of \eqref{eq:action-main} with respect to the complex variable $t$, keeping $w$ fixed and writing $u_t$ as $S_t$. We use the chain rule and use the notation $z=T_t(w)$ to obtain
\begin{align*}\label{derivSt}
    \frac{\partial S_t}{\partial t}+\frac{\partial S_t}{\partial z}\frac{\partial z}{\partial t}+\frac{\partial S_t}{\partial\bar z}\frac{\partial\bar z}{\partial t}=\frac 12 m_0(w)^2
\end{align*}
at almost every point. But $\partial z/\partial t=m_0(w)$ and $\partial\bar z/\partial t=0$, and we obtain
\begin{equation}\label{derivSt2}
\frac{\partial S_t}{\partial t}+\frac{\partial S_t}{\partial z}m_0(w)=\frac 12 m_0(w)^2.
\end{equation}
But according to \eqref{eq:cauchy-main}, $m_0(w)=m_t(z)=\partial_z S_t(z)$. Using this identity on both sides of \eqref{derivSt2} gives the desired PDE for $S_t$ at almost every point. 

Now, $\partial_z S_t=m_t(z)$, and this function is continuous in $(t,z)$ by \eqref{eq:cauchy-main}. Thus, the right-hand side of \eqref{eq:HJ-main} is continuous in $(t,z)$, showing that $\partial_t S_t$ is also continuous in $(t,z)$. Thus $S_t$ is jointly $C^1$ and \eqref{eq:HJ-main} holds everywhere. Since $m_t(z)=m_0(T_t^{-1}(z))$ is locally Lipschitz in $(t,z)$, so are $\partial_z S_t$ and $\partial_t S_t=-m_t^2/2$. Hence $S_t$ is locally $C^{1,1}$.
\end{proof}
\medskip

\textbf{Uniformity and Sobolev convergence}.

\begin{lemma}[Compactness of the Cauchy kernel]
\label{lem:cauchy-kernel}
Let $\nu_n$ and $\nu$ be probability measures on $\C$
with $\nu_n\to\nu$ weakly as $n\to \infty$. Then, for every $1\le p<2$,
\[
 m_{\nu_n}\longrightarrow m_\nu
 \qquad\text{in }L^p_{\loc}(\C).
\]
Consequently, if $u_n$ and $u$ are the corresponding
logarithmic potentials, up to additive constants, then
\[
 u_n\longrightarrow u\quad\text{in }L^1_{\loc}(\C)
 \quad\Longrightarrow\quad
 u_n\longrightarrow u\quad\text{in }W^{1,p}_{\loc}(\C).
\]
\end{lemma}

\begin{proof}
Fix a bounded disk $B\subset\C$ and set
\[
 K(z)=\frac1z,\qquad
 K_\epsilon(z)=
 \frac{\bar z}{\max\{|z|^2,\epsilon^2\}}.
\]
Since $K_\epsilon\in C_b(\C)$, by weak convergence and
dominated convergence theorem, we have
\begin{equation*}
 \|K_\epsilon*(\nu_n-\nu)\|_{L^p(B)}
 \longrightarrow 0.
\end{equation*}
Moreover,
\begin{equation*}
 \|K-K_\epsilon\|_{L^p(\C)}^p
 \le\int_{|z|<\epsilon}|z|^{-p}\dd A(z)
 =\frac{2\pi}{2-p}\epsilon^{2-p}.
\end{equation*}
Hence, by Minkowski's inequality, one has
\begin{align*}
 \limsup_{n\to\infty}
 \|m_{\nu_n}-m_\nu\|_{L^p(B)}
 &\le 2\|K-K_\epsilon\|_{L^p(\C)}\\
 &\le 2\left(\frac{2\pi}{2-p}\right)^{1/p}
 \epsilon^{2/p-1}.
\end{align*}
Letting $\epsilon\downarrow0$ proves the first assertion.

Finally, putting $v_n=u_n-u$, we have
\begin{equation*}
 \partial_z v_n=m_{\nu_n}-m_\nu.
\end{equation*}
By Poincar\'e's inequality, we get
\begin{equation*}
 \|v_n\|_{W^{1,p}(B)}
 \le C_{B,p}\left(
 \|v_n\|_{L^1(B)}
 +2\|m_{\nu_n}-m_\nu\|_{L^p(B)}
 \right)\longrightarrow 0.
\end{equation*}
\end{proof}

\begin{proof}[Proof of locally uniform Sobolev convergence]
Normalize $P_N$ to be monic. Fix a compact set $K\Subset D_L$,
a bounded disk $B\subset\C$, and $1\le p<2$.
Let $d_{\mathrm{BL}}$ denote the bounded Lipschitz metric.
If either uniform convergence assertion fails, there exist
$\varepsilon>0$, $N_k\to\infty$, and $t_k\in K$ such that
\[
 d_{\mathrm{BL}}(\nu_{Q_{N_k,t_k}},\mu_{t_k})
 +\|u_{N_k,t_k}-S_{t_k}\|_{W^{1,p}(B)}
 \ge\varepsilon.
\]
By compactness of $K$ and Theorem~\ref{thm:globalcompact},
we may pass to a subsequence along which
\[
 t_k\to t_*\in K,\qquad
 u_{N_k,t_k}\to u=S_\nu
 \quad\text{in }L^1_{\loc}(\C),\qquad
 \nu_{Q_{N_k,t_k}}\weakto\nu.
\]

Choose $\max_{t\in K}|t|<v<L^{-1}$ and set
$\Sigma_s=\frac v2 I+D_s$.
We first apply \eqref{eq:general-envelope} to $t_k\to t_*$
and then to the constant sequence with value $t_*$.
By the fixed-time convergence proved above, for every $a\in\mathbb{C}$, we have
\begin{equation*}
 \sup_{z\in\mathbb{C}}\{u(z)-F_{\Sigma_{t_*},a}(z)\}
 =J_v(a)
 =\sup_{z\in\mathbb{C}}\{S_{t_*}(z)-F_{\Sigma_{t_*},a}(z)\}.
\end{equation*}
The initial maximizer $z_0(a)$ is unique by
Proposition~\ref{prop:global-maximizers}. Hence
$J_v\in C^1(\C)$ by Proposition~\ref{prop:DiffAndUniqueMax}.
By \eqref{eq:uniquecontact}, both suprema have the same maximizer
\[
 Z(a)=a+\Sigma_{t_*}\nabla J_v(a)
     =T_{t_*}(z_0(a)),
\]
where the last equality follows from
\eqref{eq:local-transport-contact} at the fixed time $t_*$.
Thus
\[
 u(Z(a))
 =J_v(a)+F_{\Sigma_{t_*},a}(Z(a))
 =S_{t_*}(Z(a)).
\]
Since $z_0$ and $T_{t_*}$ are onto $\C$, we have
$u=S_{t_*}$ on $\C$ and
$\nu=(4\pi)^{-1}\Delta u=\mu_{t_*}$.

Lemma~\ref{lem:cauchy-kernel} now gives
\[
 u_{N_k,t_k}\longrightarrow S_{t_*}
 \qquad\text{in }W^{1,p}(B).
\]
By joint $C^1$ regularity and \eqref{eq:weak-main},
\[
 S_{t_k}\to S_{t_*}\quad\text{in }C^1(\overline B),
 \qquad
 d_{\mathrm{BL}}(\mu_{t_k},\mu_{t_*})
 \le \|m_0\|_\infty |t_k-t_*|\to0.
\]
The triangle inequality contradicts the lower bound
$\varepsilon$.

Finally, under \eqref{eq:LUI},
Proposition~\ref{thm:potentials} gives
\[
 \left\|\frac1N\log|Q_{N,t}|^2-u_{N,t}\right\|_{W^{1,p}(B)}
 =\frac{2|B|^{1/p}}{N}\log A_N\longrightarrow0
\]
uniformly in $t$. Thus $Q_{N,t}$ may replace
$\widehat Q_{N,t}$ in \eqref{eq:W1p}.
\end{proof}
\textbf{Lipschitz estimates for $m_t$} To complete the proof of Theorem \ref{thm:main}, it remains only to verify the Lipschitz estimate for the Cauchy transform $m_t$ of $\mu_t$. 
\begin{proof}
We estimate the transport map $T_t$ as follows. For all $w$ and $w'$, we have
\begin{equation}\label{eq:bilip}
 (1-|t|L)|w-w'|\le |T_t(w)-T_t(w')|
 \le(1+|t|L)|w-w'|.
\end{equation}
If $|t|L<1$, the equation $T_t(w)=z$ is equivalent to
$w=z-tm_0(w)$, whose right side is a contraction of $\C$.
Thus $T_t$ is onto as well as one-to-one, and is a bi-Lipschitz
homeomorphism with
$\Lip(T_t^{-1})\le(1-|t|L)^{-1}$.

The bound \eqref{eq:lip-main} follows directly from \eqref{eq:bilip}.
\end{proof}
\medskip

\subsection{Continuation while the transport remains regular}
 We define
\begin{equation}\label{eq:regularregion}
 b(t)=\inf_{w\ne w'}\frac{|T_t(w)-T_t(w')|}{|w-w'|},
 \qquad \mathcal{R}=\{t\in\C:b(t)>0\},
\end{equation}
and let $\mathcal{R}_0$ be the connected component containing $0$. Since $m_0$ is bounded, $T_t$ is proper. If $b(t)>0$, it is injective and onto  by invariance of domain and properness. Thus $\mathcal R$ is precisely the region where $T_t$ has a global Lipschitz inverse. We have $\mathcal R$ is open since $|b(t)-b(s)|\le L|t-s|$. 

\begin{proposition}
\label{prop:continuation}
The sets $\mathcal{R}$ and $\mathcal{R}_0$ are open, and
$D_L\subseteq\mathcal R_0$.
All conclusions of Theorem~\ref{thm:main} hold on
$\mathcal{R}_0$, with \eqref{eq:lip-main} replaced by
\begin{equation}\label{eq:continuationlip}
 \Lip(m_t)
 =\frac{1}{\operatorname{dist}(t,\C\setminus\mathcal R)}
 \le\frac{L}{b(t)},\qquad t\in\mathcal R_0.
\end{equation}
In particular, weak convergence and the convergence in
\eqref{eq:W1p} are uniform on compact subsets of
$\mathcal R_0$, with the original normalization $A_N$
in \eqref{eq:W1p}.
\end{proposition}

\begin{proof}
Using \eqref{eq:regularregion} and the reverse triangle inequality, we have
\[
 |b(t)-b(s)|
 \le\Lip(T_t-T_s)
 \le L|t-s|.
\]
Thus, $\mathcal R$ is open, as is each of its components.
Since $b(0)=1$, we have $b(t)\ge1-L|t|$, whence
$D_L\subseteq\mathcal R_0$.

Suppose $E$ is the set of $s\in\mathcal R_0$ for which all
conclusions of Theorem~\ref{thm:main} except
\eqref{eq:lip-main} hold in a neighborhood of $s$
with $A_N$.
Then, we have $E$ is open and $D_L\subseteq E$.

\smallskip

Fix $s\in E$, by \eqref{eq:cauchy-main}, we have
\[
 m_s=m_0\circ T_s^{-1},\qquad
 L_s:=\Lip(m_s)
 \le L\Lip(T_s^{-1})=\frac{L}{b(s)}.
\]
Since $m_0$ is not a constant, $L_s>0$.
For every $\delta\in\C$,
\[
 T_{s+\delta}=(\Id+\delta m_s)\circ T_s.
\]
Hence, we have
\[
 b(s+\delta)\ge(1-|\delta|L_s)b(s)>0
 \qquad\text{for }|\delta|<1/L_s,
\]
so
\[
 r(s):=\operatorname{dist}(s,\C\setminus\mathcal R)
 \ge\frac1{L_s}.
\]

Conversely, if $m_s(y)\ne m_s(y')$, then
\[
 \delta=-\frac{y-y'}{m_s(y)-m_s(y')}
 \quad\Longrightarrow\quad
 T_{s+\delta}(T_s^{-1}(y))
 =T_{s+\delta}(T_s^{-1}(y')).
\]
Thus $s+\delta\notin\mathcal R$ and
\[
 r(s)\le
 \inf_{m_s(y)\ne m_s(y')}
 \frac{|y-y'|}{|m_s(y)-m_s(y')|}
 =\frac1{L_s}.
\]
Therefore $r(s)=1/L_s$, proving
\eqref{eq:continuationlip} on $E$.

For $t=s+\delta$ with $|\delta|<r(s)$, we write
\begin{equation*}
 \Phi_\delta=\Id+\delta m_s.
\end{equation*}
Since
$
 Q_{N,t}=\mathcal{H}_{N,\delta}Q_{N,s},$
we may apply Theorem~\ref{thm:main} to  $Q_{N,s}$, whose empirical measures
converge to the compactly supported law $\mu_s$.
Using $\Phi_\delta\circ T_s=T_t$, we obtain
\begin{align*}
 \nu_{Q_{N,t}}
 &\rightharpoonup (\Phi_\delta)_\#\mu_s
 =(T_t)_\#\mu_0=:\mu_t,\\
 m_t\circ T_t
 &=m_s\circ T_s=m_0,\\
 S_t\circ T_t
 &=S_s\circ T_s+\operatorname{Re}(\delta m_0^2)\\
 &=S_0+\operatorname{Re}(t m_0^2).
\end{align*}
Therefore, $T_t$ is orientation-preserving and bi-Lipschitz. The regularity of $S_t$ and
\eqref{eq:HJ-main} follow by
$t=s+\delta$.

Let $B_N(s)$ be the normalization
\eqref{eq:normalization} for $Q_{N,s}$ with a cutoff
beyond $\supp\mu_s$.
At $\delta=0$, Theorem~\ref{thm:main} gives convergence
to $S_s$ in $L^1_{\loc}$ with $B_N(s)$, while $s\in E$
gives the same limit with $A_N$.
Subtracting on any fixed disk gives
\begin{equation*}c_N(s):=\frac{2}{N}\log\frac{B_N(s)}{A_N}
 \longrightarrow 0.
\end{equation*}
For every $t\in B(s,r(s))$,
\begin{equation*}
 \frac1N\log\left|\frac{Q_{N,t}}{A_N}\right|^2
 =
 \frac1N\log\left|\frac{Q_{N,t}}{B_N(s)}\right|^2
 +c_N(s)
 \quad\text{a.e.}
\end{equation*}
Since $c_N(s)$ is independent of $z$ and $t$, the
convergence in \eqref{eq:W1p} holds with $A_N$
uniformly on compact subsets of $B(s,r(s))$.
Thus $B(s,r(s))\subseteq E$.

Finally, if $s_n\in E$ and $\lim\limits_{n\to\infty}s_n= t\in\mathcal R_0$,
then
\[
 \lim\limits_{n\to\infty}r(s_n)=
 \operatorname{dist}(t,\C\setminus\mathcal R)>0.
\]
Hence $t\in B(s_n,r(s_n))\subseteq E$ for all large $n$.
Thus $E$ is relatively closed in $\mathcal R_0$, and
connectedness gives $E=\mathcal R_0$.
A finite cover by disks $B(s,r(s)/2)$ gives both
uniform convergence assertions on each compact
subset of $\mathcal R_0$.
\end{proof}

The argument stops at parameters where $b(t)=0$. For example, for the unit circular law, $m_0(w)=\bar w$ in the disk and $T_1$ collapses that disk to a segment. Its inverse cannot remain Lipschitz there.

\section{Global selection by a contour minimum--maximum}
\label{sec:globalproof}

Let us assume that the Cauchy transform $m_0$ of the initial measure $\mu_0$ is Lipschitz with constant $L$. Even under this assumption, the Gaussian integration method used in the previous sections may not uniquely determine the limiting root measure at time $t$ unless $\vert t\vert<1/L$. Specifically, even if the open set $U$ in Theorem \ref{thm:local-contacts} is chosen to be as large as possible, the set $\Omega_t$ may not be a set of full measure in the plane. In the case $\mu_0$ is radial, Section \ref{sec:nonuniformRadial}, shows that \emph{under certain additional assumptions on} $\mu_0$, the set $\Omega_t$ may remain a set of full measure for all $t$, even though $T_t$ is not always injective. But if these additional assumptions do not hold, $\Omega_t$ may not have full measure; in that case, Theorem \ref{thm:local-contacts} does not uniquely determine the limiting root measure $\mu_t$ of the evolved polynomials.

In this section, we use a different method, based on contour integrals. We continue to assume $m_0$ is Lipschitz. Under this assumption, we establish a universality result, namely that the $\mu_t$ is uniquely determined by $\mu_0$, independent of the choice of $P_N$ with limiting root measure $\mu_0$. As discussed in Remark \ref{rem:nonuniqueness}, this universality result fails unless some restriction is imposed on $\mu_0$. Nevertheless, it is possible that universality may hold under weaker assumptions than the Lipschitz assumption we use here. 

\subsection{Expressing the heat flow as a contour integral}

For $t>0$, the forward heat operator may be computed as
\begin{equation}\label{eq:contour1}
\left(\exp\left\{\frac{t}{2N}\partial_z^2\right\}p\right)(z)=\sqrt{\frac{N}{2\pi t}}\int_{\mathbb R}e^{-N(z-w)^2/(2t)}p(w)\,dw,\quad z\in\mathbb C.
\end{equation}
This is the standard PDE formula, except that we take $z\in \mathbb C$. In this paper, however, we follow the convention used in \cite{HHJK2025} of putting a minus sign in the exponent in the heat operator in Definition \ref{def:heat}. (This choice ultimately makes no difference, since we also take $t$ to be an arbitrary complex number.) If we take $t>0$ in Definition \ref{def:heat} (the backward heat operator) we can just rotate the contour in \eqref{eq:contour1}, with a factor of $i$ to convert between a Lebesgue integral over the vertical line and a contour integral. (Compare Theorem 2.3 in \cite{HHJK2025b}.) Once we have a contour integral formula, we can deform the contour within a wide class without changing the value of the integral.  

We now give a similar integral formula for arbitrary values of $t$, with a class of contours that is sufficiently large for our purposes.
\begin{definition}[Admissible contours]\label{def:admissible-contours}
Fix $t\in\C\setminus\{0\}$, choose a square root of $t$,
and set
\[
 \eta_t=\frac{i\sqrt t}{\sqrt{|t|}}.
\]
Let $\mathcal C_t$ be the class of oriented contours
$\Gamma$ admitting a parametrization
$\gamma:\R\to\C$ of the form
\[
 \gamma(s)=
 \begin{cases}
 b_-+s\eta_t, & s\le0,\\
 \gamma_0(s), & 0\le s\le1,\\
 b_++(s-1)\eta_t, & s\ge1,
 \end{cases}
\]
where $b_-,b_+\in\C$ and
$\gamma_0:[0,1]\to\C$ is a piecewise $C^1$ curve satisfying
\[
 \gamma_0(0)=b_-,\qquad \gamma_0(1)=b_+.
\]
Each contour is oriented in the direction of increasing $s$.
\end{definition}

\begin{lemma}
\label{lem:uniform-contour}
Fix $t_*\ne 0$ and an oriented contour
$\Gamma\in\mathcal C_{t_*}$.
We write
\begin{equation*}
 w_\pm(s)=b_\pm\pm s\eta,\qquad s\ge 0,\qquad
 \eta=\frac{i\sqrt{t_*}}{\sqrt{|t_*|}},
\end{equation*}
where $\sqrt{t_*}$ is chosen in a way such that $\Gamma$ runs from
the ray $w_-$ to the ray $w_+$.
On a sufficiently small disk
$V\Subset\mathbb{C}\setminus\{0\}$ centered at $t_*$, take the
holomorphic branch of $\sqrt t$ with this value at $t_*$.
Then, we have
\begin{equation}\label{eq:heat-contour}
 \widehat Q_{N,t}(z)
 =\frac{1}{i\sqrt t}\sqrt{\frac{N}{2\pi}}
 \int_\Gamma
 \widehat P_N(w)e^{N(z-w)^2/(2t)}\dd w
 \qquad(t\in V,\ z\in\mathbb{C})
\end{equation}
where $\Gamma$ is fixed throughout $V$.

For $A\ge0$, set
\[
 \Gamma_A:=w_-([A,\infty))\cup w_+([A,\infty)).
\]
There exists $c>0$ such that for all compact $K\subset\C$
one can choose $A_K>0$ with
\begin{equation}\label{contour_rep}
 \sup_{\substack{t\in V\\z\in K}}
 \int_{\Gamma_A}
 \left|\widehat P_N(w)e^{N(z-w)^2/(2t)}\right|\,|\dd w|
 \le e^{-cNA^2}
 \qquad(A\ge A_K,\ N\ge1).
\end{equation}
\end{lemma}

\begin{proof}
Since $\eta^2/t_*=-1/|t_*|$, we select $V$ small enough such that
\begin{equation}\label{eq:uniform-sector}
\operatorname{Re}\frac{\eta^2}{t}
 \le-c_0<0\qquad(t\in V).
\end{equation}
By \eqref{eq:globalbound} at time $t=0$,
\begin{equation*}
 |\widehat P_N(w)|\le(R+1+|w|)^N.
\end{equation*}
Thus, for $w=b\pm s\eta$, $s\ge 0$, and $b,z$ in fixed
compact sets, we have
\begin{equation}\label{eq:uniform-tail}
 \frac{1}{N}\log\left|
 \widehat P_N(w)e^{N(z-w)^2/(2t)}\right|
 \le C+\log(1+s)+Cs-\frac{c_0}{2}s^2
\end{equation}
uniformly in $t\in V$.
For large $s$ the right side is at most $-c_0s^2/4$.
The two tails therefore contribute at most
\[
 2\int_A^\infty e^{-Nc_0s^2/4}\dd s
 \le\frac{4}{Nc_0A}e^{-Nc_0A^2/4},
\]
which  proves \eqref{contour_rep} with $c=c_0/4$ after
increasing $A_K$.

For fixed $N$ and $z$, from the uniform tail estimate we imply that
both sides of \eqref{eq:heat-contour} are holomorphic in $t$
on $V$. We choose $\epsilon\in (0,1)$ such that
\begin{equation*}  
 I:=\{\lambda t_*:\lambda\in (1-\epsilon,1+\epsilon)\}
 \subset V.
\end{equation*}
Because $t_*$ is an accumulation point of $I$ in $V$, using the
identity theorem in complex analysis, so it suffices to establish
\eqref{eq:heat-contour} for all $t\in I$.

For $t=\lambda t_*\in I$, the chosen branch of the square
root satisfies
\begin{equation*}
 i\sqrt t=i\sqrt{\lambda}\sqrt{t_*}
          =\sqrt{|t|}\,\eta.
\end{equation*}
We put
\begin{equation*}
 G(w)=\widehat P_N(w)e^{N(z-w)^2/(2t)},
 \qquad L_A^\pm=[b_\pm,z]\pm A\eta.
\end{equation*}
By \eqref{eq:uniform-tail}, for sufficiently large $A$, we have
\begin{equation*}
 \left|\int_{L_A^\pm}G(w)\dd w\right|
 \le |z-b_\pm|e^{-Nc_0A^2/4}
 \longrightarrow 0.
\end{equation*}
Since $G$ is entire, by Cauchy's theorem, we have
\begin{equation*}
     \left|
 \int_{\Gamma\setminus\Gamma_A}G(w)\dd w
 -\eta\int_{-A}^A G(z+s\eta)\dd s
 \right|
 \le\sum_\pm\left|\int_{L_A^\pm}G(w)\dd w\right|.
\end{equation*}

Letting $A\to\infty$ and using
$i\sqrt t=\sqrt{|t|}\,\eta$, we obtain
\begin{equation*}
 \int_\Gamma G(w)\dd w
 =i\sqrt t\int_\R
 \widehat P_N(z+i\sqrt t\,x)e^{-Nx^2/2}\dd x.
\end{equation*}

By the Gaussian moment formula, we can write the right side of
\eqref{eq:heat-contour} as
\begin{align*}
 \sqrt{\frac{N}{2\pi}}\int_\R
 \widehat P_N(z+i\sqrt t\,x)e^{-Nx^2/2}\dd x
 =
 \sum_{k=0}^{\lfloor N/2\rfloor}
 \frac{1}{k!}\left(-\frac{t}{2N}\right)^k
 \widehat P_N^{(2k)}(z)
 =\widehat Q_{N,t}(z).
\end{align*}

Finally, since $V\Subset\mathbb{C}\setminus\{0\}$, the logarithm
of the modulus of the prefactor is
$\frac12\log N+O(1)$ uniformly $t\in V$.
\end{proof}

\subsection{A contour representation of the limiting root measure}
In this section, assume that $m_0$ is globally Lipschitz and use the half-potential
\[
 U_0=\tfrac12 S_0,\qquad M=\|m_0\|_\infty.
\]
Thus $U_0\in C^{1,1}(\C)$, $\nabla U_0=(\operatorname{Re}m_0,-\operatorname{Im}m_0)$, and $U_0$ is globally $M$-Lipschitz. We set
\begin{equation}\label{eq:minmax-definition}
 F_{t,z}(w)=U_0(w)+\operatorname{Re}\frac{(z-w)^2}{2t},
 \qquad
 h_t(z)=\inf_{\Gamma\in\mathcal C_t}\ \sup_{w\in\Gamma}F_{t,z}(w).
\end{equation}
The maximum along an individual contour is finite and attained because $F_{t,z}$ tends to $-\infty$ on both tails.

\begin{theorem}\label{thm:global-selection}
Assume the Cauchy transform of $\mu_0$ is globally Lipschitz. Fix $t\ne0$ and let $t_N\to t$. Then
\[
 \lim\limits_{N\to\infty}N^{-1}\log|\widehat Q_{N,t_N}|= h_t
 \quad\text{in }L^1_{\loc}(\C),
\]
where $h_t$ is as in \eqref{eq:minmax-definition}. It follows that $\nu_{Q_{N,t}}$ converges vaguely to the measure
\[
\mu_t=\frac{1}{2\pi}\Delta h_t.
\]
Then by Theorem \ref{thm:globalcompact}, we can say that $\mu_t$ is a probability measure---so that vague convergence upgrades to weak convergence---and that the log potential $S_t$ of $\mu_t$ is given by
\begin{equation}\label{eq:global-minmax-potential}
 S_t=2h_t.
\end{equation}
In particular $h_t$ is subharmonic. This selection theorem, the short-time result at zero, and the Cauchy-kernel lemma imply Theorem~\ref{thm:alltime-main}. 

For Lebesgue almost every $z\in\mathbb C$, there exists $w\in\mathbb C$ such that $T_t(w)=z$ and 
\begin{equation}\label{StAndS0}
S_t(z)=S_0(w)+\operatorname{Re}\left[t\,m_0(w)^2\right].
\end{equation}
\end{theorem}

Note that for $\vert t\vert\ge 1/L$, there will typically be several values of $w$ for which $T_t(w)=z$; the contour method selects the correct such $w$ for which \eqref{StAndS0} holds. 

We emphasize that for general $t\in\mathbb C$, the measure $\mu_t$ will not equal the pushed-forward measure $(T_t)_\#\mu_0 $, even though $(T_t)_\#\mu_0 $ is well defined for all $t$. (See Example \ref{ex:circular}.) 

A similar contour selection result is established in \cite[Section~3]{HJK2026} for the heat flow on high powers of a fixed polynomial. (Our result here does not cover this case, because in the setting of \cite{HJK2026}, the measure $\mu_0$ is supported on a finite set and its Cauchy transform is not Lipschitz.) The proof here uses local $L^1$ convergence of logarithmic moduli and a projective growth bound instead of a fixed analytic phase.

\subsection{Elementary properties of the contour value}

For $Y>0$ and $E\subseteq\C$, set
\[
 \mathcal P_Y(E)=
 \{\gamma\in C([0,1],E):
   \gamma(0)=-iY,\ \gamma(1)=iY\}.
\]

\begin{lemma}[Finiteness, Lipschitz continuity, and compact reduction]
\label{lem:minmax-elementary}
Let $t>0$. Then $h_t$ is finite and $\Lip(h_t)\le M$.
For every nonempty bounded set $K\subset\C$, there exist
$R,Y_0>0$ such that, for all $Y\ge Y_0$ and $z\in K$,
\begin{equation*}
h_t(z)=\inf_{\gamma\in\mathcal P_Y(E)}
 \max_{0\le s\le1}F_{t,z}(\gamma(s)),
 \qquad E=\mathbb{C}\ \text{or}\ E=[-R,R]+i[-Y,Y].
\end{equation*}
Moreover, one has
\begin{equation*}
 \sup_{\substack{z\in K,\ |x|\le R\\ |y|\ge Y}}
 F_{t,z}(x+iy)<\inf_{z\in K}h_t(z).
\end{equation*}
\end{lemma}

\begin{proof}
The Lipschitz bound on $U_0$ gives, uniformly for $z\in K$,
\begin{equation*}
 F_{t,z}(x+iy)
 =\frac{x^2-y^2}{2t}+O_{K,t}(1+|x|+|y|).
\end{equation*}
Every contour in $\mathcal C_t$ meets $\R$, and
$i\R\in\mathcal C_t$. Hence, for $z\in K$,
\begin{equation*}
 -\infty<b:=\inf_{\zeta\in K,\,x\in\R}F_{t,\zeta}(x)
 \le h_t(z)\le\max_{y\in\R}F_{t,z}(iy)<\infty.
\end{equation*}

Translation by $d\in\mathbb{C}$ preserves $\mathcal C_t$, and
\begin{equation*}
 |F_{t,z+d}(w+d)-F_{t,z}(w)|
 =|U_0(w+d)-U_0(w)|\le M|d|.
\end{equation*}
Taking suprema and then infima gives
$|h_t(z+d)-h_t(z)|\le M|d|$.

Choose $R>\sup_{z\in K}|\operatorname{Re}z|+tM$.
By the growth estimate above, there exists $Y_0>0$ such that
\begin{equation*}
     \sup_{\substack{z\in K,\ |x|\le R\\ |y|\ge Y_0}}
 F_{t,z}(x+iy)<b.
\end{equation*}

Fix $Y\ge Y_0$ and put $Q=[-R,R]+i[-Y,Y]$.
Let $c_E$ denote the path infimum in the statement.

For $\gamma\in\mathcal P_Y(\mathbb{C})$, choose polygonal paths
$\gamma_n\in\mathcal P_Y(\mathbb{C})$ converging uniformly to $\gamma$.
Each $\gamma_n$ meets $\R$. Appending the rays
$\{\pm is:s\ge Y\}$ therefore gives
\begin{equation*}
 h_t(z)\le\max_s F_{t,z}(\gamma_n(s))
 \longrightarrow\max_s F_{t,z}(\gamma(s)).
\end{equation*}
Hence $h_t(z)\le c_\mathbb{C}\le c_Q$.

Conversely, parametrize $\Gamma\in\mathcal C_t$
from bottom to top.
We write $y(s)=\operatorname{Im}\Gamma(s)$ and set
\begin{equation*}
 s_+=\min\{s:y(s)=Y\},\qquad
 s_-=\max\{s<s_+:y(s)=-Y\}.
\end{equation*}
Then $|y(s)|\le Y$ on $[s_-,s_+]$. Since
\begin{equation*}
     \operatorname{sgn}(x)\,\partial_xF_{t,z}(x+iy)
 \ge\frac{|x|-|\operatorname{Re}z|}{t}-M>0
 \qquad (|x|\ge R),
\end{equation*}

horizontal projection of $\Gamma([s_-,s_+])$ onto $Q$
cannot increase the action.
Join the projected endpoints to $\pm iY$ along the
horizontal edges, where $F_{t,z}<b$. Thus, we have
\begin{equation*}
 c_Q\le\sup_{w\in\Gamma}F_{t,z}(w)
 \qquad(\Gamma\in\mathcal C_t).
\end{equation*}
Taking the infimum over $\Gamma$ yields $c_Q\le h_t(z)$.
\end{proof}

For $t\ne 0$, put $q=\sqrt t/\sqrt{|t|}$. Then, we have
\begin{equation*}
 \mathcal C_t=q\mathcal C_{|t|},\qquad
 F_{t,q\zeta}(q\xi)
 =U_0(q\xi)+\operatorname{Re}
 \frac{(\zeta-\xi)^2}{2|t|}.
\end{equation*}
Since $\xi\mapsto U_0(q\xi)$ is $M$-Lipschitz, the lemma
applies in the rotated coordinates. In particular,
$h_t$ is finite and $\Lip(h_t)\le M$ for every $t\ne0$.

\subsection{Generic target points under Lipschitz regularity}

Here and below, \emph{generic} means for almost every target
$z\in\C$ with respect to planar Lebesgue measure.
The exceptional set may depend on the fixed time $t$.

\begin{lemma}[Finite nondegenerate fibers and distinct actions]
\label{lem:generic-saddles}
Fix $t>0$. For almost every $z\in\C$, the critical set of
$F_{t,z}$ is finite and nonempty, and distinct critical points
have distinct values. At each critical point, $\nabla_w F_{t,z}$
is differentiable and the symmetric Hessian $D_w^2F_{t,z}$
has either two positive eigenvalues or two eigenvalues of
opposite signs.
\end{lemma}

\begin{proof}
Identify $\C$ with $\R^2$ and set
$\mathsf R=\operatorname{diag}(1,-1)$. Then
\begin{equation}\label{eq:critical-real}
 T_t(w)-z=t\mathsf R\nabla_w F_{t,z}(w),\qquad
 DT_t(w)=t\mathsf R D_w^2 F_{t,z}(w),
\end{equation}
where the second identity holds wherever $\nabla U_0$ is
differentiable. Thus the critical set is
\[
 \mathcal W_z=T_t^{-1}(\{z\})
 \subseteq\overline B(z,tM).
\]
It is compact by continuity of $T_t$ and nonempty by
Brouwer's fixed point theorem applied to
$w\mapsto z-tm_0(w)$ on this disk.

By Rademacher's theorem, $D^2U_0$ exists almost everywhere
and agrees almost everywhere with the weak Hessian.
Since $\Delta U_0=2\pi\rho_0$ in distributions, outside
a null set $N$ the Hessian is symmetric and
\[
 \tr D_w^2F_{t,z}(w)
 =\tr D^2U_0(w)
 =2\pi\rho_0(w)\ge0.
\]
Put $C=\{w\notin N:\det DT_t(w)=0\}$.
Since $T_t$ is Lipschitz, $|T_t(N)|=0$, and the area
formula gives
\[
 |T_t(C)|\le\int_C|\det DT_t(w)|\,\dd A(w)=0.
\]
See \cite[Sections~3.1 and~3.3]{EvansGariepy2015}.

For $z\notin T_t(N\cup C)$ and $w\in\mathcal W_z$,
invertibility of $DT_t(w)$ gives
\[
 |T_t(w+h)-T_t(w)|\ge c_w|h|
 \qquad (|h|<r_w)
\]
for some $c_w,r_w>0$. Hence every point of the compact
set $\mathcal W_z$ is isolated, so $\mathcal W_z$ is finite.
By \eqref{eq:critical-real}, the Hessian is nonsingular,
and its nonnegative trace excludes negative definiteness.

For $n\ge1$, let
\[
 E_n=\{z\in\C:\exists\,u,v\in\mathcal W_z,\
 |u-v|\ge1/n,\ F_{t,z}(u)=F_{t,z}(v)\}.
\]
Each $E_n$ is closed by continuity and the bound
$\mathcal W_z\subseteq\overline B(z,tM)$.

If $|E_n|>0$, choose a Lebesgue density point
$z\in E_n\setminus T_t(N\cup C)$.
Since $\mathcal W_z$ is finite, there is a unit vector
$e$ such that
\[
 \langle\mathsf R(v-u),e\rangle\ne0
 \qquad(u,v\in\mathcal W_z,\ u\ne v).
\]
Every open cone at $z$ in direction $e$ meets $E_n$
arbitrarily close to $z$. Thus there exist $h_k\ne0$ with
\[
 h_k\to0,\qquad
 \frac{h_k}{|h_k|}\to e,\qquad
 z+h_k\in E_n.
\]
Choose $u_k,v_k\in\mathcal W_{z+h_k}$ with
$|u_k-v_k|\ge1/n$ and
$F_{t,z+h_k}(u_k)=F_{t,z+h_k}(v_k)$.
Passing to a subsequence, we have $u_k\to u$ and
$v_k\to v$, where
\[
 u,v\in\mathcal W_z,\qquad
 |u-v|\ge1/n,\qquad
 F_{t,z}(u)=F_{t,z}(v).
\]
The lower bound at $u$ and $v$ gives
\[
 |u_k-u|+|v_k-v|=O(|h_k|).
\]
Since $F_{t,z}(w)$ is jointly $C^{1,1}$ in $(z,w)$ and
$\nabla_wF_{t,z}(u)=0$, Taylor's formula yields
\begin{equation}\label{eq:branch-action-gradient}
 F_{t,z+h_k}(u_k)=F_{t,z}(u)
 +\frac1t\langle\mathsf R(z-u),h_k\rangle
 +O(|h_k|^2).
\end{equation}
Subtracting the analogous expansion for $v_k$ and
dividing by $|h_k|$ gives
\[
 0=\frac1t\left\langle\mathsf R(v-u),
      \frac{h_k}{|h_k|}\right\rangle+O(|h_k|)
 \longrightarrow
 \frac1t\langle\mathsf R(v-u),e\rangle\ne0,
\]
a contradiction. Thus $\bigcup_{n\ge1}E_n$ is null.
\end{proof}

\subsection{The selected saddle and a good contour}

\begin{lemma}[Local quadratic form]\label{lem:weak-morse}
Let $f\in C^{1,1}$ near $0\in\R^2$, with $\nabla f(0)=0$.
Suppose $\nabla f$ is differentiable at $0$ with nonsingular
symmetric derivative $H$. There is a local $C^1$ diffeomorphism
$\Psi$, bi-Lipschitz near $0$, such that
\[
 \Psi(0)=0,\qquad D\Psi(0)=I,\qquad
 f(x)-f(0)=\tfrac12\langle H\Psi(x),\Psi(x)\rangle.
\]
If $H$ is indefinite and $e$ is a unit eigenvector for its
negative eigenvalue, there is a neighborhood $U$ of $0$ such that
$U\cap\{f<f(0)\}$ has exactly two components, containing $se$
and $-se$, respectively, for all sufficiently small $s>0$.
\end{lemma}

\begin{proof}
In an orthonormal eigenbasis of $H$, write
\[
 q(x)=\tfrac12(\lambda_1x_1^2+\lambda_2x_2^2),\qquad
 r(x)=f(x)-f(0)-q(x).
\]
Since $\nabla r(x)=o(|x|)$, integration along radial segments gives
$r(x)=o(|x|^2)$. Set $\alpha(0)=0$ and
$\alpha(x)=2r(x)/|x|^2$ for $x\ne0$. Then
\[
 |\alpha(x)|+|x|\,|\nabla\alpha(x)|
 \le 6\frac{|r(x)|}{|x|^2}
      +2\frac{|\nabla r(x)|}{|x|}
 \longrightarrow0.
\]
For $|x|$ sufficiently small, define
\[
 \Psi_j(x)=x_j\sqrt{1+\alpha(x)/\lambda_j},
 \qquad j=1,2.
\]
Then $\Psi(x)=x+o(|x|)$ and, for $x\ne0$,
\[
 \|D\Psi(x)-I\|
 \le C\bigl(|\alpha(x)|+|x|\,|\nabla\alpha(x)|\bigr)
 \longrightarrow0.
\]
Thus $\Psi$ is $C^1$ and $\|D\Psi-I\|\le1/2$ on a small ball.
Hence $\Psi$ is bi-Lipschitz there, with a $C^1$ inverse.
Moreover,
\[
 q(\Psi(x))
 =q(x)+\tfrac12\alpha(x)|x|^2
 =f(x)-f(0).
\]
If $\lambda_1<0<\lambda_2$, take $U=\Psi^{-1}(B(0,\delta))$
for small $\delta>0$. In this ball, $\{q<0\}$ consists of the
two sectors
\[
 |y_2|<\sqrt{-\lambda_1/\lambda_2}\,|y_1|,
 \qquad \pm y_1>0.
\]
Since $\Psi$ preserves each half-axis, the assertion follows.
\end{proof}

\begin{lemma}[Components at the minimax level]
\label{lem:relative-attachment}
Let $f\in C^{1,1}_{\loc}(\R^2)$ satisfy
$|\nabla f(x)|\to\infty$ as $|x|\to\infty$. Suppose
\begin{equation}\label{eq:block-exit-level}
 c=\inf_{\substack{\gamma\in C([0,1],\R^2)\\
            \gamma(0)=a_-,\ \gamma(1)=a_+}}
       \max_{0\le s\le1}f(\gamma(s))
 >\max\{f(a_-),f(a_+)\}.
\end{equation}
Let $\Omega_\pm$ be the components of $\{f<c\}$ containing
$a_\pm$, respectively. Then $\Omega_-\ne\Omega_+$ and
\begin{equation}\label{eq:block-entrance}
 \partial\Omega_\pm\cap\{x:f(x)=c,\ \nabla f(x)=0\}
 \ne\varnothing.
\end{equation}
If $p$ is the only critical point at level $c$ and
$\nabla f$ is differentiable at $p$ with nonsingular symmetric
derivative, then $p$ is a saddle. The two local components of
$\{f<c\}$ at $p$ lie one in $\Omega_-$ and one in $\Omega_+$.
\end{lemma}

\begin{proof}
The components of $\{f<c\}$ are open and path connected.
If $\Omega_-=\Omega_+$, a path in this component would have
maximum strictly less than $c$, contradicting
\eqref{eq:block-exit-level}.
Also, $\partial\Omega_\pm\subseteq\{f=c\}$.

Let $\Phi_s$ be the flow of the bounded, locally Lipschitz field
\begin{equation}\label{eq:relative-vector-field}
 X=-\frac{\nabla f}{1+|\nabla f|^2}.
\end{equation}
Along any trajectory $x(s)$,
\[
 |\dot x(s)|^2
 \le-\frac{d}{ds}f(x(s))
 =\frac{|\nabla f(x(s))|^2}{1+|\nabla f(x(s))|^2}.
\]
In particular, $\Phi_s(a_\pm)\in\Omega_\pm$ for $s\ge0$.

Choose paths $\gamma_n$ from $a_-$ to $a_+$ with
\[
 \max_{0\le s\le1} f(\gamma_n(s))\le c+\frac1n.
\]
Since $\Phi_1\circ\gamma_n$ joins $\Omega_-$ to $\Omega_+$,
it meets both boundaries. Fix either sign. Choose $t_n\in[0,1]$
with $\Phi_1(\gamma_n(t_n))\in\partial\Omega_\pm$ and put
\[
 x_n(s)=\Phi_s(\gamma_n(t_n)).
\]
Since $f(x_n(1))=c$,
\begin{equation}\label{eq:relative-image}
 \int_0^1|\dot x_n(s)|^2\,\dd s
 \le\int_0^1\frac{|\nabla f(x_n(s))|^2}
                     {1+|\nabla f(x_n(s))|^2}\,\dd s
 =f(x_n(0))-c\le\frac1n.
\end{equation}
Choose $s_n\in[0,1]$ where the second integrand is at most $1/n$.
Then $\nabla f(x_n(s_n))\to0$, so $x_n(s_n)$ is bounded.
By Cauchy--Schwarz and \eqref{eq:relative-image},
\[
 |x_n(1)-x_n(s_n)|\le n^{-1/2}.
\]
Thus, along a subsequence, $x_n(s_n)$ and $x_n(1)$ converge to
the same point in $\partial\Omega_\pm$. By continuity of $\nabla f$,
this point is critical, proving \eqref{eq:block-entrance}.

If $p$ is the only critical point at level $c$, then
\[
 p\in\partial\Omega_-\cap\partial\Omega_+.
\]
Thus every neighborhood of $p$ meets both components.
In the coordinates of Lemma~\ref{lem:weak-morse}, a definite
quadratic form would give either an empty or a connected local
strict sublevel set. Hence the Hessian is indefinite, and its
two local sublevel components belong to $\Omega_-$ and $\Omega_+$,
one each.
\end{proof}

\begin{lemma}[The selected saddle and contour]
\label{lem:good-contour}
Fix $t>0$. For every $z\in\C$, $h_t(z)$ is a critical value of
$F_{t,z}$. If $z$ satisfies Lemma~\ref{lem:generic-saddles},
there is a unique critical point $w_*$ at this level. It is a
saddle, and there exists $\Gamma\in\mathcal C_t$ such that
\begin{equation}\label{eq:good-contour}
 F_{t,z}(w_*)=h_t(z),\qquad
 F_{t,z}(w)<h_t(z)
 \quad(w\in\Gamma\setminus\{w_*\}).
\end{equation}
For some $r>0$, $\Gamma$ traverses $B(w_*,r)$ exactly once,
along a diameter in the negative eigendirection. For every
$0<\delta<r$ there exists $\kappa_\delta>0$ such that
\[
 \sup_{w\in\Gamma\setminus B(w_*,\delta)} F_{t,z}(w)
 \le h_t(z)-\kappa_\delta.
\]
\end{lemma}

\begin{proof}
Put $f=F_{t,z}$ and $c=h_t(z)$. Then
\[
 |\nabla f(w)|\ge \frac{|w-z|}{t}-M
 \longrightarrow\infty
 \qquad (|w|\to\infty).
\]
For $Y$ sufficiently large, set $a_\pm=\pm iY$.
By Lemma~\ref{lem:minmax-elementary},
\[
 \sup_{s\ge Y}f(\pm is)<c
 =\inf_{\substack{\gamma(0)=a_-\\ \gamma(1)=a_+}}
    \max_{0\le s\le1} f(\gamma(s)),
\]
where the infimum is over continuous paths in $\C$.
Hence \eqref{eq:block-entrance} gives a critical point at level $c$.

For a generic target, Lemma~\ref{lem:generic-saddles} gives
uniqueness and nondegeneracy at this level. By
Lemma~\ref{lem:relative-attachment}, the point $w_*$ is a saddle.
Orient a unit eigenvector $e$ for the negative eigenvalue so that
\[
 w_*\pm se\in\Omega_\pm\qquad(0<s\le r_0)
\]
for some $r_0>0$. Join $a_-$ to $w_*-r_0e$ in $\Omega_-$
and $w_*+r_0e$ to $a_+$ in $\Omega_+$ by polygonal paths.
Insert the oriented segment $w_*+se$, $-r_0\le s\le r_0$,
and append the two vertical rays.

The polygonal paths and rays are closed and avoid $w_*$,
so a sufficiently small ball meets only the inserted segment.
This proves \eqref{eq:good-contour}. The stated gap follows by
compactness of the remaining finite pieces and the uniform
bound on the rays.
\end{proof}
\par\medskip
\noindent
\begin{minipage}[c]{.455\linewidth}
\centering
\begin{tikzpicture}[x=1.02cm,y=1.02cm,font=\small]

 \definecolor{sectorfill}{RGB}{207,235,231}
 \definecolor{sectorink}{RGB}{0,88,94}
 \definecolor{crossingink}{RGB}{85,47,153}

 \draw[gray!45,fill=gray!3]
 (-2.63,-1.38) rectangle (2.63,1.38);

 \foreach \s in {-1,1}{
  \fill[sectorfill]
  (0,0)
  --(\s*1.38,1.38)
  --(\s*2.62,1.38)
  --(\s*2.62,-1.38)
  --(\s*1.38,-1.38)
  --cycle;

  \draw[sectorink,semithick]
  (-1.38,-\s*1.38)--(1.38,\s*1.38);
 }

 \node[sectorink] at (-1.85,.57) {$\Omega_-$};
 \node[sectorink] at (1.85,.57) {$\Omega_+$};

 \node at (0,.92) {$f>c$};
 \node at (0,-.92) {$f>c$};

 \node[sectorink] at (-1.88,-.78) {$f<c$};
 \node[sectorink] at (1.88,-.78) {$f<c$};

 \draw[crossingink,very thick,->,>=stealth]
 (-2.4,0)--(2.4,0);

 \fill[crossingink] (0,0) circle (2pt);

 \node[crossingink,anchor=north west,inner sep=2pt]
 at (.48,-.04) {$w_*$};

\end{tikzpicture}
\end{minipage}
\hfill
\begin{minipage}[c]{.525\linewidth}
\small
\textbf{The contour near the saddle.}
After rescaling the coordinates in Lemma~\ref{lem:weak-morse},
$f-c=-y_1^2+y_2^2$. The diagonals represent the level $f=c$.
The two shaded sectors lie in different components of $\{f<c\}$.
The arrow follows the contour from $\Omega_-$ through $w_*$
to $\Omega_+$.
\end{minipage}
\par

\subsection{Local Fourier recovery at a selected saddle}

The Fourier estimate below allows zeros arbitrarily close to the
saddle. We keep the integration segment fixed and vary only the
frequency.

\begin{lemma}[Local Fourier recovery]\label{lem:fourier-recovery}
Let $g_N$ be holomorphic on a fixed open neighborhood of the rectangle
\[
 R=\{s+i\eta:|s|\le r,\ |\eta|\le\eta_0\},
 \qquad r,\eta_0>0.
\]
Suppose $N^{-1}\log|g_N|\to f$ in $L^1_{\loc}$ there, where
$f$ is continuous and subharmonic. Assume on $R$ that
\begin{equation}\label{eq:fourier-local-shape}
 f(0)=H,\qquad
 f(s+i\eta)\le H-cs^2+C\eta^2
 \qquad(c,C>0).
\end{equation}
For $\xi\in\R$, set
\[
 B_N(\xi)=\int_{-r}^r g_N(s)e^{-iN\xi s}\dd s.
\]
For any fixed $d>0$, every choice of $\xi_N$ maximizing
$|B_N|$ on $[-d,d]$ satisfies
\begin{equation}\label{eq:fourier-recovered}
 \xi_N\longrightarrow0,\qquad
 \lim_{N\to\infty}\frac1N\log|B_N(\xi_N)|=H.
\end{equation}
\end{lemma}

\begin{proof}
By Lemma~\ref{lem:hartogs}, there are $\varepsilon_N\to0$ such that
\begin{equation}\label{eq:fourier-upper}
 |g_N(s+i\eta)|
 \le e^{N(H-cs^2+C\eta^2+\varepsilon_N)}
 \qquad(s+i\eta\in R).
\end{equation}
Fix $0<\delta<d$ and choose
\begin{equation}\label{eq:fourier-choices}
 0<b<\eta_0,\qquad Cb\le\delta/2,\qquad
 \kappa=\min\{cr^2,\delta b/2\}.
\end{equation}

We first prove that $L_N=\|g_N\|_{L^2(-r,r)}$ satisfies
\begin{equation}\label{eq:fourier-line-energy}
 \lim_{N\to\infty}\frac1N\log L_N=H.
\end{equation}
Put
\[
 D=(-r,r)+i(0,b),\qquad
 G_N(\zeta)=g_N(\zeta)e^{iN\delta\zeta}.
\]
Since $C\eta^2-\delta\eta\le-\delta\eta/2$ for $0\le\eta\le b$,
\[
 |G_N|\le e^{N(H-\kappa+\varepsilon_N)}
 \quad\text{on the top and vertical sides of }D.
\]
On the bottom side, $|G_N|=|g_N|$.
Cauchy's integral formula and Cauchy--Schwarz therefore give,
for every $K\Subset D$,
\[
 \sup_K |G_N|
 \le C_K\bigl(L_N+e^{N(H-\kappa+\varepsilon_N)}\bigr).
\]
Take a subsequence realizing
$\ell=\liminf_N N^{-1}\log L_N$.
Since
\[
 \frac1N\log|G_N(\zeta)|
 \longrightarrow f(\zeta)-\delta\operatorname{Im}\zeta
 \qquad\text{in }L^1_{\loc}(D),
\]
the bound gives, first almost everywhere and then by continuity,
\[
 f(\zeta)-\delta\operatorname{Im}\zeta
 \le\max\{\ell,H-\kappa\}
 \qquad(\zeta\in D).
\]
Letting $\zeta\to0$ from within $D$ yields $\ell\ge H$.
The reverse upper bound follows from \eqref{eq:fourier-upper}.

Plancherel's identity gives
\begin{equation}\label{eq:fourier-plancherel}
 \int_\R|B_N(\xi)|^2\dd\xi
 =\frac{2\pi}{N}L_N^2.
\end{equation}
For $|\xi|\ge\delta$, shift the segment by
$-ib\,\operatorname{sgn}\xi$.
At height $-v\operatorname{sgn}\xi$, $0\le v\le b$, we have
\[
 Cv^2-|\xi|v\le-|\xi|v/2.
\]
Thus Cauchy's theorem gives
\begin{equation}\label{eq:fourier-tail-pointwise}
 |B_N(\xi)|
 \le e^{N(H+\varepsilon_N)}
 \left(2r e^{-Nb|\xi|/2}
       +\frac{4e^{-Ncr^2}}{N|\xi|}\right),
\end{equation}
where the two vertical sides contribute at most
\[
 2e^{N(H-cr^2+\varepsilon_N)}
 \int_0^b e^{-N|\xi|v/2}\dd v.
\]
Squaring and integrating yields
\begin{equation}\label{eq:fourier-tail-integrated}
 \limsup_{N\to\infty}\frac1{2N}\log
 \int_{|\xi|\ge\delta}|B_N(\xi)|^2\dd\xi
 \le H-\kappa.
\end{equation}
Combining this with \eqref{eq:fourier-line-energy}
and \eqref{eq:fourier-plancherel} gives
\[
 e^{2N(H+o(1))}
 =\int_{-\delta}^{\delta}|B_N(\xi)|^2\dd\xi
 \le 2\delta |B_N(\xi_N)|^2
 \le 4r\delta L_N^2.
\]
Hence $N^{-1}\log|B_N(\xi_N)|\to H$.
By \eqref{eq:fourier-tail-pointwise},
$|\xi_N|<\delta$ eventually.
Since $\delta$ was arbitrary, $\xi_N\to0$.
\end{proof}

\begin{proposition}[Identification at a selected saddle]
\label{prop:saddle-identification}
Let $t_N\in\C$ converge to $t>0$ and put
\[
 v_N=\frac1N\log|\widehat Q_{N,t_N}|.
\]
For each $z_0$ satisfying Lemma~\ref{lem:generic-saddles}
at time $t$, there exist $z_N\to z_0$ such that
\[
 v_N(z_N)\longrightarrow h_t(z_0).
\]
Every subharmonic $L^1_{\loc}$ subsequential limit $v$ of $v_N$
satisfies $v(z_0)=h_t(z_0)$.
\end{proposition}

\begin{proof}
For all large $N$, write
\[
 I_{N,z}(w)
 =\widehat P_N(w)e^{N(z-w)^2/(2t_N)}.
\]
If $\zeta_N\to z$, Lemmas~\ref{lem:projective}
and~\ref{lem:hartogs} give
\[
 \frac1N\log|I_{N,\zeta_N}(w)|
 \le F_{t,z}(w)+o(1)
\]
uniformly on compact sets.
By \eqref{eq:uniform-tail}, for any fixed
$\Gamma\in\mathcal C_t$ and any finite union $\Lambda$
of its subarcs, including rays,
\[
 \limsup_N\frac1N\log
 \int_\Lambda |I_{N,\zeta_N}(w)|\,|\dd w|
 \le\sup_{w\in\Lambda}F_{t,z}(w).
\]
Taking $\Lambda=\Gamma$ and using \eqref{eq:heat-contour},
we obtain
\[
 \limsup_N v_N(\zeta_N)
 \le\inf_{\Gamma\in\mathcal C_t}
 \sup_{w\in\Gamma}F_{t,z}(w)
 =h_t(z).
\]
Given a subsequential limit $v$, pass to a further subsequence
converging almost everywhere. Then $v\le h_t$ almost everywhere,
hence everywhere by disk averages and continuity of $h_t$.

Fix $z_0$ as in the statement. Let $\Gamma$ and $w_*$ be as in
Lemma~\ref{lem:good-contour} and put $H=h_t(z_0)$.
Parametrize a sufficiently short central segment $\Gamma_0$ by
\[
 w=w_*+as,\qquad -r\le s\le r,
 \qquad |a|=1,
\]
with $s$ increasing. In the orthogonal eigendirections $a,ia$,
Taylor's formula gives
\begin{equation}\label{eq:saddle-rectangle}
 \begin{aligned}
 f(s+i\eta)
 &:=F_{t,z_0}(w_*+a(s+i\eta))\\
 &=H-\lambda s^2+\mu\eta^2+o(s^2+\eta^2)\\
 &\le H-cs^2+C\eta^2
 \end{aligned}
\end{equation}
on a sufficiently small fixed rectangle,
with $\lambda,\mu,c,C>0$.

We set
\begin{equation*}
 g_N(\zeta)=I_{N,z_0}(w_*+a\zeta).
\end{equation*}
By Lemma~\ref{lem:projective} and $\lim\limits_{N\to\infty}t_N= t$, we have
\begin{equation*}
 \frac1N\log|g_N|\longrightarrow f
 \qquad\text{in }L^1_{\loc} \quad \text{as}\quad N\to\infty.
\end{equation*}
Take $\xi_N$ from Lemma~\ref{lem:fourier-recovery} and set
\begin{equation*}
    d_N=it_N\overline a\,\xi_N,\qquad
 z_N=z_0+d_N\longrightarrow z_0.
\end{equation*}
Since $ad_N/t_N=i\xi_N$, the central integral is
\begin{equation}\label{eq:local-exact-factor}
 \begin{aligned}
 C_N
 &:=\int_{\Gamma_0}I_{N,z_N}(w)\dd w\\
 &=a\exp\!\left\{
 N\left(\frac{d_N(z_0-w_*)}{t_N}
       +\frac{d_N^2}{2t_N}\right)
 \right\}B_N(\xi_N).
 \end{aligned}
\end{equation}
For
\begin{equation*}
R_N=\int_{\Gamma\setminus\Gamma_0}I_{N,z_N}(w)\dd w,
\end{equation*}
the subarc estimate and Lemma~\ref{lem:good-contour} give,
for some $\kappa>0$, we obtain
\begin{equation}\label{eq:remainder-eventual}
 \limsup_N\frac1N\log|R_N|\le H-\kappa.
\end{equation}
By \eqref{eq:fourier-recovered} and \eqref{eq:local-exact-factor}, as $N\to \infty$, we have
\begin{equation}\label{eq:central-eventual}
 \frac1N\log|C_N|\longrightarrow H,\qquad
 \frac{R_N}{C_N}\longrightarrow0.
\end{equation}
The prefactor in \eqref{eq:heat-contour} has logarithmic rate zero.
Consequently,
\begin{equation}\label{eq:nearby-lower}
 v_N(z_N)
 =\frac1N\log|C_N+R_N|+o(1)
 \longrightarrow H\quad \text{as}\quad N\to \infty.
\end{equation}
Along the subsequence defining $v$,
Lemma~\ref{lem:hartogs} now gives
\begin{equation*}
 H\le v(z_0)\le h_t(z_0)=H.
\end{equation*}
\end{proof}

\begin{lemma}[Identification along moving complex times]
\label{lem:moving-times}
Let $t_N\to t_*\ne0$ in $\C$.
Every subharmonic $L^1_{\loc}$ subsequential limit $v$ of
$N^{-1}\log|\widehat Q_{N,t_N}|$ equals $h_{t_*}$ on $\C$.
\end{lemma}

\begin{proof}
Put
\[
 q=\frac{\sqrt{t_*}}{\sqrt{|t_*|}},\qquad
 \tau_N=q^{-2}t_N\longrightarrow |t_*|,
 \qquad
 \widetilde P_N(\zeta)=q^{-N}P_N(q\zeta).
\]
Rotation preserves $A_N$. For the rotated potential
$\widetilde U_0(\zeta)=U_0(q\zeta)$, we have
\[
 \Ht_{N,\tau_N}\widetilde P_N(\zeta)
 =q^{-N}Q_{N,t_N}(q\zeta),
 \qquad
 \widetilde h_{|t_*|}(\zeta)=h_{t_*}(q\zeta).
\]
Proposition~\ref{prop:saddle-identification} applied to the rotated
sequence gives $v=h_{t_*}$ almost everywhere, using only the
exceptional set at the limiting time.
Disk averages give equality everywhere since $v$ is subharmonic
and $h_{t_*}$ is continuous.
\end{proof}

\begin{remark}[The role of nearby targets]
\label{rem:no-pointwise-sp}
For $g_N(\zeta)=\zeta e^{-N\zeta^2}$,
\eqref{eq:fourier-local-shape} holds with $H=0$ and $c=C=1$,
yet $B_N(0)=0$ by oddness. The freedom to take $\xi_N\to0$
in \eqref{eq:fourier-recovered} is therefore important.

The proof also works with $C\eta^2$ replaced by $\omega(|\eta|)$,
where $\omega(0)=0$ and $\omega(v)=o(v)$ as $v\downarrow0$.
It suffices to choose $b$ so that $\omega(v)\le\delta v/2$
for $0\le v\le b$.

A linear cusp can prevent recovery. For
\[
 g_N(\zeta)=e^{-N\zeta^2}\cos(N\zeta),
\]
the limiting function is
\[
 f(s+i\eta)=-s^2+\eta^2+|\eta|.
\]
Indeed, convergence is locally uniform off $\R$, and
subharmonic compactness gives convergence in $L^1_{\loc}$
since $N^{-1}\log|g_N|\le f$.
The Gaussian Fourier transform gives
\[
 B_N(\xi)
 =\frac12\sqrt{\frac{\pi}{N}}\,
 \sum_{\pm} e^{-N(\xi\pm1)^2/4}
 +O_r(N^{-1}e^{-Nr^2}).
\]
Thus every $\xi_N\to0$ satisfies
\[
 \limsup_N\frac1N\log|B_N(\xi_N)|
 \le-\min\{1/4,r^2\}<0=f(0).
\]
\end{remark}

\subsection{Completion of the all-time proof}

\begin{proof}[Proof of Theorems~\ref{thm:global-selection}
and~\ref{thm:alltime-main}]
Set $h_0=U_0=S_0/2$, $M=\|m_0\|_\infty$ and
$v_{N,t}=N^{-1}\log|\widehat Q_{N,t}|$. 
Let $s_N\to s$ and $t_N\to t$ in $\mathbb{C}$ as $N\to\infty$. Choose $q_N^2=t_N-s_N$
with $q_N\to q$, so $q^2=t-s$. Since $A_N$ is independent of
time, the semigroup identity and Gaussian moments give
\[
 \widehat Q_{N,t_N}(z)=\sqrt{\frac{N}{2\pi}}
 \int_\R\widehat Q_{N,s_N}(z+iq_Nx)e^{-Nx^2/2}\dd x.
\]
Suppose $v_{N,s_N}\to g$ in $L^1_{\loc}$ with $g$ subharmonic,
or locally uniformly with $g\equiv-\infty$. Then
\[
 \limsup_N v_{N,t_N}(z)
 \le\sup_{x\in\R}\{g(z+iqx)-x^2/2\}.
\]
Indeed, put $\phi_N(x)=v_{N,s_N}(z+iq_Nx)-x^2/2$.
By \eqref{eq:globalbound}, for $|x|\ge A$ and $A$
sufficiently large,
\[
 \phi_N(x)\le C_z+\log(1+|x|)-x^2/2\le-x^2/4
 \qquad\text{uniformly in }N.
\]
Along a subsequence realizing the limsup below, the maximizers
in $[-A,A]$ have a convergent subsequence.
Lemma~\ref{lem:hartogs} therefore gives
\[
 \limsup_N\max_{|x|\le A}\phi_N(x)
 \le \sup_{|x|\le A}\{g(z+iqx)-x^2/2\}.
\]
For $g\equiv-\infty$ this follows from local uniform convergence.
Taking absolute values in the integral and letting $A\to\infty$
proves the comparison, since the tails have logarithmic rate
at most $-A^2/4$.

By \eqref{eq:globalbound} and subharmonic compactness,
every subsequence of $v_{N,t_N}$ has a further subsequence
converging in $L^1_{\loc}$ or tending locally uniformly to
$-\infty$. The latter would imply $v_{N,0}(z)\to-\infty$
for every $z$ by comparison from $t_N$ to $0$, contradicting
$v_{N,0}\to U_0$ in $L^1_{\loc}$ by
Lemma~\ref{lem:projective}.

Let $v$ be a subharmonic subsequential limit. For $t\ne0$,
Lemma~\ref{lem:moving-times} gives $v=h_t$.
For $t=0$, comparison in both directions gives
\[
 \limsup_N v_{N,t_N}(z)\le U_0(z),\qquad
 \limsup_N v_{N,0}(z)\le v(z)
\]
along the chosen subsequence. Passing to a further subsequence
with both convergences almost everywhere gives $v=U_0$ almost
everywhere, hence everywhere by disk averages. Thus $h_t$ is
subharmonic and, whenever $t_N\to t$,
\begin{equation*}
 v_{N,t_N}\longrightarrow h_t
 \qquad\text{in }L^1_{\loc}(\mathbb{C}).
\end{equation*}

For $t\ne0$, Lemma~\ref{lem:good-contour} and rotation give,
for every $z\in\C$, a critical point $w_*$ of $F_{t,z}$ with
$F_{t,z}(w_*)=h_t(z)$. Since
\begin{equation*}
 0=2\partial_wF_{t,z}(w_*)
   =m_0(w_*)-\frac{z-w_*}{t},
\end{equation*}
we obtain
\begin{equation*}
 z=T_t(w_*),\qquad
 2h_t(z)=S_0(w_*)+\operatorname{Re}\bigl(t m_0(w_*)^2\bigr),
\end{equation*}
as claimed in \eqref{StAndS0}.
These identities also hold at $t=0$ with $w_*=z$.

For fixed $t\ne0$ and large $|z|$, every such $w_*$ lies in
$\overline B(z,|t|M)$. On this disk $m_0$ is holomorphic and
$m_0'(w)=O(|z|^{-2})$. Thus $w\mapsto z-tm_0(w)$ is a contraction
of the disk into itself. Its fixed point $W_t(z)$ is holomorphic
by the inverse function theorem and satisfies $W_t(z)=z+O(1/z)$.
The action formula and \eqref{eq:infinity} show that $h_t$ is
harmonic near infinity and $h_t(z)=\log|z|+o(1)$.

Hence $\mu_t=(2\pi)^{-1}\Delta h_t$ is a positive compactly
supported measure. The function
\[
 H_t(z)=h_t(z)-\int_\C\log|z-w|\,\dd\mu_t(w)
\]
has zero distributional Laplacian. By Weyl's lemma and disk
averages, $H_t$ is harmonic on $\C$. Since
$H_t(z)=(1-\mu_t(\C))\log|z|+o(1)$ at infinity,
the mean-value property at $0$ gives $\mu_t(\C)=1$.
Thus $H_t(z)\to0$ at infinity, so $H_t\equiv0$.
This proves \eqref{eq:global-minmax-potential} and the action
formula for $S_t=2h_t$.

By Lemma~\ref{lem:minmax-elementary} and \eqref{eq:gradient},
$\Lip(h_t)\le M$ for all $t\in\C$.
Finiteness of $h_t$ excludes atoms, and $m_t=2\partial_z h_t$
in distributions gives
\begin{equation}\label{eq:global-cauchy-bounded}
 \|m_t\|_{L^\infty(\C)}
 =\|\nabla h_t\|_{L^\infty(\C)}\le M.
\end{equation}

For fixed $s,t\in\C$, pass to a subsequence with
$v_{N,t}\to h_t$ almost everywhere. The comparison gives,
first almost everywhere and then by continuity,
\begin{equation*}
 h_t(z)\le h_s(z)+
 \sup_{x\in\R}\{M\sqrt{|t-s|}\,|x|-x^2/2\}
 =h_s(z)+\tfrac12M^2|t-s|.
\end{equation*}
Interchanging $s$ and $t$ yields
\begin{equation*}
 \|S_t-S_s\|_{L^\infty(\mathbb{C})}\le M^2|t-s|.
\end{equation*}

Let $t_N\to t$. Both $u_{N,t_N}=2v_{N,t_N}$ and $S_{t_N}$
converge to $S_t$ in $L^1_{\loc}$. Taking distributional
Laplacians and using that all measures have mass one, we get
\begin{equation*}  
 \nu_{Q_{N,t_N}}\weakto\mu_t,\qquad
 \mu_{t_N}\weakto\mu_t.
\end{equation*}
By Lemma~\ref{lem:cauchy-kernel}, both potentials converge in
$W^{1,p}_{\loc}$ for $1\le p<2$. Thus, for every bounded disk $B$
and any bounded-Lipschitz metric $d_{\mathrm{BL}}$, we have
\begin{equation*}
 d_{\mathrm{BL}}(\nu_{Q_{N,t_N}},\mu_{t_N})
 +\|u_{N,t_N}-S_{t_N}\|_{W^{1,p}(B)}\longrightarrow 0 \quad \text{as}\quad N\to \infty.
\end{equation*}
If uniformity failed on a compact time set, a violating sequence
of times would have a convergent subsequence, contradicting this
limit. This proves \eqref{eq:global-convergence} and
\eqref{eq:global-W1p}.
\end{proof}

\subsection{An independent proof of the short-time result}
\label{ss:independent-proof}

We now derive Theorem~\ref{thm:main} from the contour formula
without using the Gaussian norm transfer identity.

\begin{corollary}[Short-time transport]
\label{cor:hall-ho-complete}
Suppose that $\nu_{P_N}$ converges weakly to $\mu_0$, where $\mu_0$ is a compactly
supported probability measure and $\Lip(m_0)\le L$ with $L>0$.
For $|t|<1/L$, the map $T_t(w)=w+t m_0(w)$ is a bi-Lipschitz
homeomorphism of $\C$ and
 $\nu_{Q_{N,t}}$ converges weakly to $\mu_t=(T_t)_\#\mu_0.$

For every $z\in\mathbb{C}$, one has
\begin{align}
 S_t(z)&=S_0(T_t^{-1}(z))
 +\operatorname{Re}\!\bigl(t\,m_0(T_t^{-1}(z))^2\bigr),
 \label{eq:answer1}\\
 m_t(z)&=m_0(T_t^{-1}(z)).
 \label{eq:answer2}
\end{align}
\end{corollary}

\begin{proof}[Proof of Corollary~\ref{cor:hall-ho-complete}]
For $t\in D_L$ and $z\in\C$, the map $w\mapsto z-tm_0(w)$
is a contraction. Hence $T_t$ is bijective and
\begin{equation*}
 (1-|t|L)|w'-w|\le |T_t(w')-T_t(w)|
 \le (1+|t|L)|w'-w|.
\end{equation*}
For $t\ne0$, by Lemma~\ref{lem:good-contour} and rotation, we have
$h_t(z)=F_{t,z}(w)$ at a critical point $w$. Since
$T_t(w)=z$, necessarily $w=T_t^{-1}(z)$. By
\eqref{eq:global-minmax-potential},
\begin{equation*}
 S_t(z)=2F_{t,z}(w)
 =S_0(w)+\operatorname{Re}\frac{(z-w)^2}{t}
 =S_0(w)+\operatorname{Re}\bigl(t\,m_0(w)^2\bigr).
\end{equation*}
Thus \eqref{eq:answer1} holds for every $z\in\C$.
At $t=0$ it follows from $T_0=\Id$.

To differentiate \eqref{eq:answer1}, let $|t|,|t'|\le r<1/L$.
We write $t'=t+\sigma$, $z'=z+\zeta$ and
\begin{equation*}
 w=T_t^{-1}(z),\qquad w'=T_{t'}^{-1}(z')=w+u,\qquad
 m=m_0(w),\qquad d=m_0(w')-m.
\end{equation*}
With $M=\|m_0\|_\infty$, we have
\begin{equation*}
 \zeta=u+\sigma m+t'd,\qquad |d|\le L|u|,\qquad
 |u|\le\frac{|\zeta|+M|\sigma|}{1-rL}.
\end{equation*}
Applying \eqref{eq:answer1} at $(t',z')$ and $(t,z)$, we obtain
\begin{align*}
 S_{t'}(z')-S_t(z)
 &=2\operatorname{Re}(m\zeta)
   -\operatorname{Re}(m^2\sigma)+R,\\
 R&=S_0(w')-S_0(w)-2\operatorname{Re}(mu)
      +\operatorname{Re}(t'd^2).
\end{align*}
By \eqref{eq:gradient}, we get
\begin{equation*}
 |R|\le L(1+rL)|u|^2
 \le\frac{L(1+rL)}{(1-rL)^2}
       (|\zeta|+M|\sigma|)^2.
\end{equation*}
Hence the Wirtinger derivatives satisfy
\begin{equation*}
 \partial_z S_t(z)=m_0(T_t^{-1}(z)),\qquad
 \partial_t S_t(z)=-\tfrac12\bigl(\partial_z S_t(z)\bigr)^2.
\end{equation*}
The bound on $u$ makes both derivatives locally Lipschitz in
$(t,z)$. Thus $(t,z)\mapsto S_t(z)$ is locally $C^{1,1}$ and
$\Lip(\partial_z S_t)\le L/(1-|t|L)$.

Since $\pi\mu_t=\partial_{\bar z}\partial_z S_t$ in distributions,
$\mu_t$ has a bounded density $\rho_t$. Its Cauchy transform is
continuous by local integrability of $1/z$ and compactness of
$\supp\mu_t$. Hence the distributional identity
$m_t=\partial_z S_t$ holds pointwise, proving \eqref{eq:answer2}.

The isotopy $T_{st}$, $0\le s\le1$, shows that $T_t$ preserves
orientation. Applying the chain rule as in
Section~\ref{ss:pushforward} to $m_t\circ T_t=m_0$ gives, almost
everywhere,
\begin{equation*}
 \pi\rho_t(T_t(w))\det DT_t(w)
 =(\partial_w T_t)(\partial_{\bar w}m_0)
  -(\partial_{\bar w} T_t)(\partial_w m_0)
 =\pi\rho_0(w).
\end{equation*}
Thus $\mu_t=(T_t)_\#\mu_0$ by change of variables.
By Theorem~\ref{thm:alltime-main}, weak convergence and
\eqref{eq:W1p} hold uniformly on compact subsets of $D_L$.
\end{proof}

\section{All-time convergence for a nonuniform radial class}\label{sec:nonuniformRadial}

This section applies the local result in Theorem \ref{thm:local-contacts} to the case in which $\mu_0$ is radial and satisfies a certain monotonicity condition. We will show (essentially) that the set $\Omega_0$ in that theorem can be taken to be the complement of a certain disk with the property that the corresponding set $\Omega_t=T_t(\Omega_0)$ is the complement of an interval in the $x$-axis. In that case, the function $u_t$ in the theorem is uniquely determined by \eqref{eq:local-action-contact} on $\Omega_t$ and thus on Lebesgue-almost-every point in the plane. Theorem \ref{thm:globalcompact} then ensures that $\nu_{Q_{N,t}}$ converges weakly to a probability meaure $\mu_t$ whose log potential is $u_t$. 

The key point is then that the log potential of $u_t$ is a locally integrable function on the plane. Thus, $u_t$ is completely determined \emph{as a distribution} by its value on any set whose complement has Lebesgue measure zero. In particular, the integral of $u_t$ against a test function is completely determined by the values of $u_t$ on $\Omega_t$. This result does not, however, exclude the possibility that $\mu_t$ (the distributional Laplacian of $u_t$) could have mass on the complement of $\Omega_t$---which will indeed be the case in this section.

\subsection{The radial hypothesis and the limiting law}
Let $\mu_0$ be rotationally invariant and compactly supported. Write
\begin{equation}\label{eq:radialF}
 F(s)=\mu_0(\{z:|z|^2\le s\}),\qquad q(s)=\frac{F(s)}s\quad(s>0).
\end{equation}
We impose the condition
\begin{equation}\label{eq:radialcondition}
 q \text{ is nonincreasing on }(0,\infty).
\end{equation}
This condition would be satisfied, for example, if $\mu_0$ is absolutely continuous on $\mathbb C\setminus \{0\}$ (possibly with an atom at 0) and the density of $\mu_0$ (with respect to the Lebesgue measure on $\mathbb R^2$) is a nonincreasing function of $\vert z\vert$. 

\begin{example}
We may take the density $\rho_0$ of $\mu_t$ with respect to Lebesgue measure to be
\[
\rho_0(z)= \frac{1}{2\pi\beta}\vert z\vert^{\frac{1}{\beta}-2}\,\mathbf{1}_{\{\vert z\vert <1\}},
\]
for $\beta\ge 1/2$, where the condition on $\beta$ ensures that the density is nonincreasing with the radius. The case $\beta=1/2$ is the circular law. In this case, the measure $\mu_0$ is the limiting root distribution of the Littlewood--Offord polynomials $P_N$ with parameter $\beta\ge 1/2$. The limiting root distribution of $Q_{N,t}$ is computed in this case in \cite[Proposition 8.3]{HHJK2025}. 
\end{example}

For $v>0$, let $\mathrm{sc}_v$ denote the probability semicircle law of variance $v$ on the real axis:
\begin{equation}\label{eq:semicircle}
 \dd\mathrm{sc}_v(x)=\frac{\sqrt{4v-x^2}}{2\pi v}\,
 \mathbf 1_{[-2\sqrt v,2\sqrt v]}(x)\dd x.
\end{equation}
For $t>0$, put
\begin{equation}\label{eq:radialthreshold}
 s_t=\sup\{s>0:tq(s)\ge1\},\qquad r_t=\sqrt{s_t},\qquad
 \alpha_t=s_t/t,
\end{equation}
with $s_t=0$ when the set is empty. Taking the outermost threshold is important when $q$ has a plateau. 

In this setting, it is not hard to show that the transport map in Definition \ref{def:transportAndDisk} can be computed explicitly as:
\begin{equation}\label{eq:outertransport}
 T_t(w)=w+tq(|w|^2)\bar w,\qquad |w|>0.
\end{equation}
(See \cite[Definition 3.1]{HHJK2025}.)
\begin{theorem}[All-time deterministic radial universality]\label{thm:radial}
Assume \eqref{eq:radialcondition} and let $P_N$ have degree
$N$ with $\nu_{P_N}$ converges weakly to $\mu_0$ as $N\to \infty$. For $t\in \mathbb{R}_{+}$, one has
\begin{equation}\label{eq:radiallaw}
 \nu_{Q_{N,t}}\rightharpoonup\mu_t
 =(T_t)_\#\bigl(\mu_0|_{\{|w|>r_t\}}\bigr)
   +\alpha_t\,\mathrm{sc}_{s_t},\qquad
 T_t(w)=w+tq(|w|^2)\bar w .
\end{equation}
Here $\alpha_t=F(s_t)$. The second term is understood as zero if
$s_t=0$ and has line density $\sqrt{(4s_t-x^2)_+}/(2\pi t)$.
For $t=\tau e^{i\theta}\ne0$, $\mu_t$ is the rotation of $\mu_\tau$
by $e^{i\theta/2}$. Both $\nu_{Q_{N,t}}\weakto\mu_t$ in the
bounded-Lipschitz metric and $u_{N,t}\to S_t$ in $W^{1,p}_{\loc}(\C)$,
$1\le p<2$, hold uniformly on compact time sets. For the potentials we
normalize $P_N$ to be monic and use $A_N$ from \eqref{eq:normalization}.
\end{theorem}

For partial collapse in the independent-coefficient setting see
\cite[Section~4]{HHJK2025}. Here the only assumption on the array
is weak convergence of its initial zero measures.

\subsection{Contacts outside the segment}
\begin{lemma}\label{lem:radialregularity}
On $(0,\infty)$, $q$ is locally Lipschitz and
$-q/s\le q'\le0$ almost everywhere. Moreover,
$S_0(w)=\psi(|w|^2)$ with $\psi'=q$ on $(0,\infty)$. Thus
$m_0(w)=q(|w|^2)\bar w$ for $w\ne0$ and
\begin{equation}\label{eq:radialtangent}
  S_0(\zeta)\le S_0(w)+q(|w|^2)(|\zeta|^2-|w|^2).
\end{equation}
If $q(0+)<\infty$, then $\Lip(m_0)\le q(0+)$.
\end{lemma}
\begin{proof}
For $0<a<b$, monotonicity of $q$ and $F$ gives
$0\le q(a)-q(b)\le (b-a)q(a)/b$. Angular averaging gives
$\psi(s)=\int\log\max(s,u)\dd F(u)$. Since $F$ is continuous for
$s>0$, $\psi'(s)=F(s)/s$. Thus $\partial_z S_0(w)=q(|w|^2)\bar w$
for $w\ne0$. Concavity gives \eqref{eq:radialtangent}, including $\zeta=0$ by a limit.
The derivative of $w\mapsto q(|w|^2)w$ has eigenvalues $q$ and
$q+2s q'$ for $s=|w|^2$, both bounded in modulus by $q$ almost
everywhere. Hence on any ball $B$ away from zero,
$\Lip(m_0|_B)\le\sup_{w\in B}q(|w|^2)$. If $q(0+)<\infty$,
the field extends by zero at the origin and $\Lip(m_0)\le q(0+)$
by integration along segments.
\end{proof}

Thus $s_t\le t$ and $q(s_t)=1/t$ if $s_t>0$. If $s_t=0$, then
$F(s)\le s/t$, so $F(0)=0$. In either case $F(s_t)=\alpha_t$.

\begin{proposition}\label{prop:radial-localcontacts}
For $v>0$ the map $a_v(w)=(1-vq(|w|^2))w$ carries $|w|>r_v$
homeomorphically onto $\C\setminus\{0\}$. For $a=a_v(w)$,
$w$ uniquely maximizes $S_0(\zeta)-|\zeta-a|^2/v$.
The map and its inverse are locally Lipschitz, and the corresponding
envelope $J_v:=J_{(v/2)I}$ belongs to $C^{1,1}_{\loc}(\C\setminus\{0\})$.
\end{proposition}
\begin{proof}
On $(r_v,\infty)$ the factor $1-vq(r^2)$ is positive and
nondecreasing. Thus $r(1-vq(r^2))$ increases strictly from zero to
infinity. Completing the square in \eqref{eq:radialtangent}
gives
\begin{equation}\label{eq:strictsupport}
 S_0(\zeta)-\frac{|\zeta-a|^2}{v}
 \le S_0(w)-\frac{|w-a|^2}{v}
 -\bigl(v^{-1}-q(|w|^2)\bigr)|\zeta-w|^2 .
\end{equation}
Here $q(|w|^2)<1/v$. On a sufficiently small ball about $w$,
$\Lip(m_0)<1/v$ by the preceding proof. The local bounds follow
from $a_v(w)=w-v\overline{m_0(w)}$ and
$\nabla J_v(a)=2(a_v^{-1}(a)-a)/v$ by \eqref{eq:uniquecontact}.
\end{proof}

\begin{proof}[Proof of Theorem~\ref{thm:radial}]
Fix $t>0$. For $v>t$ apply Theorem~\ref{thm:local-contacts} with
$\Sigma_0=(v/2)I$ and $U=\C\setminus\{0\}$. By
Proposition~\ref{prop:radial-localcontacts},
\[
 \Omega_0^{(v)}=\{|w|>r_v\},\qquad
 \Omega_t^{(v)}=T_t(\Omega_0^{(v)}).
\]
Since $|w|>r_v$ is equivalent to $vq(|w|^2)<1$ for $w\ne0$,
these source regions increase to $\{|w|>r_t\}$ as $v\downarrow t$. The images of the circles $|w|=r>r_t$ are
the ellipses
\[
 T_t(re^{i\phi})=A(r)\cos\phi+iB(r)\sin\phi,\qquad
 A(r)=r(1+tq(r^2)),\quad B(r)=r(1-tq(r^2)).
\]
The semiaxes increase strictly from $2r_t$ and $0$, respectively,
to infinity, since $|q+2s q'|\le q$ and hence $A',B'\ge1-tq(r^2)>0$
almost everywhere. Thus for $x+iy\notin I_t=[-2r_t,2r_t]$,
$x^2/A(r)^2+y^2/B(r)^2=1$ has exactly one solution. Consequently
\[
 T_t\bigl(\{|w|>r_t\}\bigr)=\bigcup_{v>t}\Omega_t^{(v)}
 =\C\setminus I_t .
\]
For these contacts, $p=2q(|w|^2)w$ in real coordinates, so
$D_t p=t m_0(w)$ and $\tfrac12\langle p,D_t p\rangle
=\operatorname{Re}(t m_0(w)^2)$. Since $I_t$ has area zero,
Theorem \ref{thm:local-contacts} gives a unique limit. For fixed $t$, Theorem~\ref{thm:local-contacts} gives
$S_t\in C^{1,1}_{\loc}(\C\setminus I_t)$ and
\begin{equation*}
 S_t(T_t(w))=S_0(w)+\operatorname{Re}(t m_0(w)^2),\qquad
 \partial_z S_t(T_t(w))=m_0(w)\qquad(|w|>r_t).
\end{equation*}
Since $\Lip(m_0)<1/t$ on sufficiently small balls in $|w|>r_t$,
$T_t$ is locally bi-Lipschitz there with positive Jacobian a.e.
By local $C^{1,1}$ regularity the measures have densities
$\rho_0,\rho_t$ on the two open regions. As in \eqref{rhotFormula},
$\pi\rho_t(T_t(w))\det DT_t(w)=\partial_{\bar w}m_0(w)=\pi\rho_0(w)$
almost everywhere. Changing variables yields
\begin{equation*}
     \mu_t|_{\C\setminus I_t}=(T_t)_\#(\mu_0|_{\{|w|>r_t\}})=:\nu .
\end{equation*}

Near infinity we have $m_0(w)=1/w$, so \eqref{eq:exteriorCauchy} and
$z=W_t(z)+t/W_t(z)$ give
\begin{equation*} 
 m_t(z)=\frac{z-\sqrt{z^2-4t}}{2t}
       =\sum_{k\ge0}\frac{C_k t^k}{z^{2k+1}},
 \qquad C_k=\frac1{k+1}\binom{2k}{k},
\end{equation*}

where the square root is asymptotic to $z$. Comparing Laurent
coefficients gives the holomorphic moments
$\int z^{2k}\dd\mu_t=C_k t^k$ and $\int z^{2k+1}\dd\mu_t=0$.
Angular averaging gives
\[
 \int z^{2k}\dd\nu(z)
 =\binom{2k}{k}t^k\int_{(s_t,\infty)}F(s)^k\dd F(s)
 =C_k t^k(1-\alpha_t^{k+1}).
\]
Indeed, only the middle term of $(w+tq(|w|^2)\bar w)^{2k}$
survives, and $F$ is continuous on $[s_t,\infty)$. The odd moments vanish by symmetry. If $\alpha_t=0$, the planar part
already has mass one. Otherwise $\mu_t-\nu$ has even moments
$\alpha_t C_k s_t^k$ and odd moments zero, precisely those of
$\alpha_t\mathrm{sc}_{s_t}$ by the substitution $x=2r_t\cos\theta$
in \eqref{eq:semicircle}. Both measures
are supported on the compact real interval $I_t$, where polynomials
are dense in $C(I_t)$. Thus they agree, including at the endpoints.
\\

For $t=\tau e^{i\theta}\ne0$ and $w=e^{i\theta/2}\xi$,
\[
 T_t(w)=e^{i\theta/2}T_\tau(\xi),\qquad
 t m_0(w)^2=\tau m_0(\xi)^2 .
\]
The rotated contacts cover the complement of $e^{i\theta/2}I_\tau$.
By \eqref{eq:local-action-contact}, $S_t(e^{i\theta/2}z)=S_\tau(z)$ a.e. The law at $\tau$ is
centrally symmetric, so either square root gives the same law. At $t=0$ each $w\ne0$ is a contact for
$v>0$ sufficiently small that $vq(|w|^2)<1$.
Theorem \ref{thm:local-contacts} and Theorem~\ref{thm:globalcompact}
therefore give weak and local $L^1$ convergence along every
$t_N\to t$. Lemma~\ref{lem:cauchy-kernel} gives local $W^{1,p}$
convergence. Approximating the limits at $t_j\to t$ by choosing
degrees $N_j\uparrow\infty$ with error less than $1/j$ in the
bounded-Lipschitz metric and in $W^{1,p}(B(0,j))$ gives continuity
in $t$. Uniformity on compact time sets follows by subsequence extraction.
\end{proof}

\begin{remark}[Partial collapse and a degenerate maximizer]\label{rem:nonlip-maximizer}
For $\rho_0(w)=2(1-|w|^2)_+/\pi$ we have $q(s)=2-s$ on $0<s\le1$.
The segment has zero mass for $0<t\le1/2$ and full mass for $t\ge1$.
For $1/2<t<1$ the mass on the segment is $(2t-1)/t^2$,
equal to $8/9$ at $t=3/4$. At $v=1/2$ the maximizer at $a=0$
is unique since $\psi(s)-2s$ decreases strictly for $s>0$.
For small $a\ne0$, $a=|w|^2w/2$, so $|w|=(2|a|)^{1/3}$.
Thus uniqueness alone does not imply Lipschitz dependence on $a$.
\end{remark}

\section{A sharp semicircle criterion and unrestricted elliptic collapse}\label{collapse.sec}

The results of this section follow from the Gaussian integral
method developed in Sections~2--4 and~6. In particular, their
proofs are independent of the contour argument in
Section~\ref{sec:globalproof}.
\subsection{Statements}

For $v>0$ the uniform law on the disk of radius $\sqrt v$
has potential
\begin{equation}\label{eq:circularpotential}
 C_v(z)=
 \begin{cases}
 |z|^2/v+\log v-1,& |z|^2\le v,\\
 \log|z|^2,& |z|^2>v
 \end{cases}
 =\inf_{b>v}\bigl\{|z|^2/b+\log b-1\bigr\}.
\end{equation}
For $t\ne0$, let $\mathrm{sc}_t$ be the rotation of
$\mathrm{sc}_{|t|}$ in \eqref{eq:semicircle} by $e^{i\arg(t)/2}$.

We first develop a general criterion for the limiting root measure of the evolved polynomials to be semicircular.

\begin{theorem}[Sharp semicircle criterion]\label{thm:collapsecriterion}
Let $\mu_0$ be a compactly supported probability measure and $t\ne0$.
The following conditions are equivalent.
\begin{enumerate}
\item\label{cond:collapse-bound} $S_0\le C_{|t|}$ on $\C$.
\item\label{cond:collapse-all} For every array with $\nu_{P_N}\weakto\mu_0$,
$\nu_{Q_{N,t}}\weakto\mathrm{sc}_t$.
\item\label{cond:collapse-one} For some such array, a subsequence of
$\nu_{Q_{N,t}}$ converges weakly to $\mathrm{sc}_t$.
\end{enumerate}
In this case $u_{N,t}\to S_{\mathrm{sc}_t}$ in $W^{1,p}_{\loc}(\C)$
for $1\le p<2$, with the normalization \eqref{eq:normalization}.
The criterion also holds for a disk and semicircle with a common translated center.
\end{theorem}
We now develop two consequences of this result. 
\begin{corollary}\label{cor:collapsewindow}
Let $R>0$ be the smallest radius of a centered disk containing
$\supp\mu_0$. Suppose
\begin{equation}\label{eq:circularexteriorassumption}
 S_0(z)=\log|z|^2\qquad (|z|>R).
\end{equation}
Then every array with initial limit $\mu_0$ collapses to
$\mathrm{sc}_t$ exactly when $|t|\ge\tau_c$, where
\begin{equation}\label{eq:tauc}
 \tau_c=\min\{v>0:S_0\le C_v\}.
\end{equation}
Furthermore, the constant $\tau_c$ satisfies
\begin{equation}\label{eq:tauc-range}
    R^2\le\tau_c\le eR^2.
\end{equation}
If $\mu_0$ is radial, then  \eqref{eq:circularexteriorassumption} holds. If, in addition,   \eqref{eq:radialcondition} holds, then $\tau_c=R^2$.

Finally, if $S_0(z)=\log\vert z\vert^2$ for all $z$ with $\vert z\vert> R'$, for some positive number $R'$, then \eqref{eq:circularexteriorassumption} holds with $R\le R'$. 
\end{corollary}

\begin{example}[Sharpness of the upper bound]\label{ex:annulus}
For the uniform law on $a\le |z|^2\le1$, $0<a<1$, subtraction of
the two disk measures gives
\begin{equation}\label{eq:annuluspotential}
 S_0=\frac{C_1-aC_a}{1-a},\qquad
 \Lip(m_0)\le\frac{2}{1-a}
\end{equation}
by Lemma~\ref{lem:radialregularity} applied to each disk. The function $S_0(\sqrt s)$
is convex on $[0,1]$, since $C_1(\sqrt s)$ is affine there and
$C_a(\sqrt s)$ is concave. For $v\ge1$, $C_v(\sqrt s)$ is affine on
$[0,1]$ and dominates $\log s=S_0(\sqrt s)$ for $s\ge1$.
Thus only $S_0(0)\le\log v-1$ remains to be checked. Hence
\begin{equation}\label{eq:annulusthreshold}
 \tau_c=\exp(1+S_0(0))=a^{-a/(1-a)}\longrightarrow e
 \qquad(a\uparrow1).
\end{equation}
Thus, the upper bound $\tau_c\le eR^2$ in \eqref{eq:tauc-range} is optimal even for globally Lipschitz Cauchy transforms.
\end{example}

Let $\mu_{S,c}$ be the image of the uniform law on the unit disk under
\begin{equation}\label{eq:ellipticmap}
 L_{S,c}(u)=\sqrt S\,u+\frac{c}{\sqrt S}\bar u,
 \qquad S>0,\quad |c|<S .
\end{equation}
\begin{corollary}[Elliptic universality with arbitrary outliers]\label{cor:ellipsealltime}
If $\nu_{P_N}$ converges weakly to $\mu_{S,c_0}$ with $|c_0|<S$, then for every $c\in\mathbb C$,
\begin{equation}\label{eq:ellipsealltime}
 \nu_{\Ht_{N,c-c_0}P_N}\weakto
 \begin{cases}
 \mu_{S,c},& |c|<S,\\
 \mathrm{sc}_c,& |c|\ge S .
 \end{cases}
\end{equation}
Weak convergence and convergence of the normalized potentials to
the potential of the indicated law in $W^{1,p}_{\loc}(\C)$, $1\le p<2$,
are locally uniform in $c$, where we use $A_N$ in
\eqref{eq:normalization}.
\end{corollary}
This removes the logarithmic tail condition discussed in
\cite[Section~9.3]{VuProjective2026} for the zero measures and
projectively normalized potentials. For monic potentials see
Proposition~\ref{thm:potentials}.

\subsection{Proofs}
We now prove the results stated in the previous subsection.
\begin{proof}[Proof of Theorem \ref{thm:collapsecriterion}]
Put $\tau=|t|$. By Theorem~\ref{thm:radial}, the disk with potential
$C_\tau$ evolves to $\mathrm{sc}_t$.

Assume \textup{(\ref{cond:collapse-bound})}. For $r>\sqrt\tau$,
\begin{equation*}
 \log r^2\le\int\log\max(r^2,|w|^2)\dd\mu_0(w)
 =\frac1{2\pi}\int_0^{2\pi} S_0(re^{i\theta})\dd\theta
 \le\log r^2 .
\end{equation*}
Equality forces $\supp\mu_0\subset\overline B(0,\sqrt\tau)$.
On each exterior circle the continuous function $C_\tau-S_0$ is
nonnegative with mean zero. Hence
\begin{equation}\label{eq:exteriorcircular}
 S_0(w)=\log|w|^2,\qquad m_0(w)=1/w\qquad (|w|>\sqrt\tau).
\end{equation}
For such $w$, choose $\tau<v<|w|^2$ and $a=(1-v/|w|^2)w$.
By Proposition~\ref{prop:radial-localcontacts}, $w$ uniquely maximizes
$C_\tau(\zeta)-|\zeta-a|^2/v$. Since $S_0\le C_\tau$ with equality
at $w$, the same holds for $S_0$. With $\Sigma_0=(v/2)I$, the two
laws thus give the same value at each target contact.
For either law every subsequential potential $u$ satisfies, by \eqref{eq:local-transport-contact} and \eqref{eq:local-action-contact},
\begin{equation}\label{eq:jcoukovskyaction}
 z=w+t/w,\qquad u(z)=\log|w|^2+\operatorname{Re}(t/w^2).
\end{equation}
The map $w\mapsto w+t/w$ covers the complement of
$e^{i\arg(t)/2}[-2\sqrt\tau,2\sqrt\tau]$. Thus $u=S_{\mathrm{sc}_t}$
almost everywhere (and, thus, in the distribution sense) so that we obtain \textup{(\ref{cond:collapse-all})}, which implies
\textup{(\ref{cond:collapse-one})}.

Conversely, under \textup{(\ref{cond:collapse-one})},
Theorem~\ref{thm:globalcompact} gives a further subsequence with
potential limit $S_{\mathrm{sc}_t}$. Comparing \eqref{eq:DoubleEquals}
for the two initial laws at $a=0$, $\Sigma_0=(v/2)I$, gives
\begin{equation}\label{eq:necessitynorm}
 \sup_z\{S_0(z)-|z|^2/v\}
 =\sup_z\{C_\tau(z)-|z|^2/v\}=\log v-1,\qquad v>\tau .
\end{equation}
The second supremum is attained at $|z|^2=v$. Taking the infimum
over $v>\tau$ in $S_0(z)\le |z|^2/v+\log v-1$ gives
\textup{(\ref{cond:collapse-bound})} by \eqref{eq:circularpotential}.
The Sobolev assertion follows from Theorem~\ref{thm:globalcompact}
and Lemma~\ref{lem:cauchy-kernel}. The translated result follows immediately, since heat flow commutes with translations.
\end{proof}

\begin{proof}[Proof of Corollary \ref{cor:collapsewindow}]
By Theorem~\ref{thm:collapsecriterion}, $S_0\le C_v$ requires
$v\ge R^2$. The maximum principle on $B(0,R+\varepsilon)$ and
$\varepsilon\downarrow0$ give $S_0\le\log R^2\le C_{eR^2}$ on
$|z|\le R$. Outside, use \eqref{eq:circularexteriorassumption}.
Now $C_v$ is continuous and nondecreasing in $v$, proving
\eqref{eq:tauc}. For radial laws use angular averaging, and under
\eqref{eq:radialcondition} apply \eqref{eq:radialtangent} at
$|w|=R$ to get $S_0\le C_{R^2}$.

If $S_0(z)=\log\vert z\vert^2$ for $\vert z\vert >R'$, then $S_0$ is harmonic for $\vert z\vert >R'$, so that $R\le R'$. Since $S_0$ is real analytic on $\vert z\vert>R$, we continue to have $S_(z)=\log\vert z\vert^2$ on this set, so that \eqref{eq:circularexteriorassumption} holds. 
\end{proof}

\begin{proof}[Proof of Corollary \ref{cor:ellipsealltime}]
We write $m_{S,c}$ for the Cauchy transform of $\mu_{S,c}$ and set
$G_c=\Id+c\,m_{S,0}$. By Lemma~\ref{lem:radialregularity},
$\Lip(m_{S,0})\le1/S$ and $G_c(\sqrt S\,u)=L_{S,c}(u)$ for $|u|\le1$.
Thus $(G_c)_\#\mu_{S,0}=\mu_{S,c}$ for $|c|<S$, and Theorem~\ref{thm:main}
gives
\begin{equation}\label{eq:ellipticcauchy}
 m_{S,c}\circ G_c=m_{S,0},\qquad
 \Lip(m_{S,c})\le (S-|c|)^{-1}.
\end{equation}
Thus $\Id+d\,m_{S,c_0}=G_{c_0+d}\circ G_{c_0}^{-1}$ is bi-Lipschitz
on $\C$ whenever $|c_0+d|<S$. For the initial law $\mu_{S,c_0}$
this disk lies in $\mathcal R_0$. At $d=-c_0$ the transport is
$G_{c_0}^{-1}$, so Proposition~\ref{prop:continuation} gives
$\nu_{R_N}\weakto\mu_{S,0}$ for $R_N=\Ht_{N,-c_0}P_N$.
Apply Theorem~\ref{thm:radial} to
$\Ht_{N,c}R_N=\Ht_{N,c-c_0}P_N$. The disk has $q(s)=1/\max(S,s)$,
giving \eqref{eq:ellipsealltime} also at $|c|=S$.

Let $B_N$ be the normalization \eqref{eq:normalization} for $R_N$.
By Lemma~\ref{lem:projective} and Proposition~\ref{prop:continuation},
$N^{-1}\log|R_N/B_N|^2$ and $N^{-1}\log|R_N/A_N|^2$ both converge to
$C_S$ in $L^1_{\loc}$. Their difference is a constant tending to zero,
unchanged by the further evolution at any $c$.
\end{proof}

\subsection*{AI declaration.} AI was not used in the preparation of this paper, except for literature search and grammar checking. 

\bibliographystyle{amsplain}
\bibliography{GaussianIntegrals2_revised_2026Oct11b}
\end{document}